\documentclass[a4paper,12pt,oneside]{amsart}

\usepackage{amssymb}  
\usepackage{latexsym} 
\usepackage{comment}
\usepackage{color}
\usepackage{colonequals}

 \usepackage{epsfig}
\usepackage{tikz}

\definecolor{darkgreen}{rgb}{0,0.5,0}
\usepackage[
        colorlinks, citecolor=darkgreen,
        pdfauthor={Roberto Pignatelli},
        pdftitle={On the Cox ring of the Horikawa surfaces},
        linktocpage        
]{hyperref}

\usepackage[alphabetic,backrefs,lite]{amsrefs} 

\usepackage[all]{xy} 

\usepackage{enumerate} 

\newcommand\sM{\ensuremath{{\mathcal M}}}

\newcommand\sO{\ensuremath{{\mathcal O}}}
\newcommand{\sR}{\ensuremath{\mathcal{R}}}

\newcommand\fs{\ensuremath{{\mathfrak s}}}

\newcommand{\FF}{\ensuremath{\mathbb{F}}}

\newcommand{\NN}{\ensuremath{\mathbb{N}}}
\newcommand{\PP}{\ensuremath{\mathbb{P}}}
\newcommand{\QQ}{\ensuremath{\mathbb{Q}}}
\newcommand{\RR}{\ensuremath{\mathbb{R}}}

\newcommand{\ZZ}{\ensuremath{\mathbb{Z}}}

\DeclareMathOperator{\Cl}{Cl}
\DeclareMathOperator{\Cox}{Cox}

\DeclareMathOperator{\NS}{NS}

\DeclareMathOperator{\Pic}{Pic}
\DeclareMathOperator{\Proj}{Proj}

\DeclareMathOperator{\Sing}{Sing}

\DeclareMathOperator{\psEff}{\overline{Eff}}

\newcommand\dual{\mathrel{\raise3pt\hbox{$\underline{\mathrm{\thinspace d
\thinspace}}$}}}
\newcommand\qe{\ifhmode\unskip\nobreak\fi\quad $\Box$}       

\def\BOX{\hfill\lower.5\baselineskip\hbox{$\Box$}}

\newtheorem{theorem}{Theorem}[section]
\newtheorem{lemma}[theorem]{Lemma}
\newtheorem{corollary}[theorem]{Corollary}
\newtheorem{proposition}[theorem]{Proposition}
\newtheorem{prop}[theorem]{Proposition}

\newtheorem*{theorem*}{Theorem}
\newtheorem*{problem*}{Problem}
\newtheorem*{question*}{Question}

\theoremstyle{remark}
\newtheorem{remark}[theorem]{Remark}

\theoremstyle{definition}
\newtheorem{definition}[theorem]{Definition}

\numberwithin{equation}{section}

\newcounter{nootje}
\renewcommand\check[1]
  {\marginpar{\tiny\begin{minipage}{20mm}\begin{flushleft}\thenootje : #1\end{flushleft}\end{minipage}}\addtocounter{nootje}{1}}
\begin{document}

\title[On the Cox ring of the Horikawa surfaces]{On the Cox ring of the Horikawa surfaces}

\author{Roberto Pignatelli}
\address{Dipartimento di Matematica,
	Universit\`a di Trento,
	via Sommarive 14,
	I-38123 Trento, Italy.}
\email{Roberto.Pignatelli@unitn.it}
\date{\today}
\thanks{
\textit{2020 Mathematics Subject Classification}: 14C20; 14J29, 14C22, 14M25.\\
\textit{Keywords}: Horikawa surfaces, Cox rings, Mori dream spaces, Noether--Lefschetz theorem.
}

 \makeatletter
    \def\@pnumwidth{2em}
  \makeatother

\begin{abstract}
We study the Cox ring of the canonical models of the Horikawa surfaces.
We consider Horikawa's stratification of their moduli spaces in terms of the geometric genus and of the image of the canonical map.

For every stratum, with the exception of an infinite series of them, we compute the Cox ring of the very general surface, proving that it is a Mori dream space. In contrast, the general surface in each of the exceptional strata is not a Mori dream space.
\end{abstract}

\maketitle

\addtocontents{toc}{\protect\setcounter{tocdepth}{1}}

\tableofcontents

\section*{Introduction}
As observed in \cite{KL}, very little is known about the Cox rings of varieties of general type. 

In the recent paper \cite{CP} with S. Coughlan, we studied the canonical threefolds of minimal volume $K^3=\frac43p_g-\frac{10}3$: those for which the 3-dimensional Noether inequality (\cite{CCJ}, \cite{CCJadd}, \cite{CH}) is an equality. The main idea was to embed them in a suitable $4$-fold, a $\PP(1,1,2,5)$-bundle over $\PP^1$, with the goal of describing their moduli space (as we later managed to do in collaboration with Y. Hu and T. Zhang in \cite{CHPZ}). 

A nice (and unexpected) application of our construction was an explicit description of the Cox ring of many of those threefolds (\cite{CP}*{Section 1.5}). Since the $4$-fold constructed was a toric variety, we just needed to apply to the embedding a theorem of Artebani and Laface \cite{AL12}*{Theorem 2.1} and the Grothendieck--Lefschetz theorem for big linear systems \cite{RS06}*{Theorem 2}.

We have since been asked several times by colleagues whether one can apply the same strategy to the analogous $2$-dimensional situation, the canonical models of the Horikawa surfaces, the surfaces with $K^2=2p_g-4$ whose moduli space has been described by Horikawa in the pioneering paper \cite{Hor76}. They form one of the most famous and studied classes of surfaces of general type. This note answers that question.

These surfaces have canonical map of degree $2$, mostly onto a Hirzebruch surface $\FF_r$, and the ruling of $\FF_r$ pulls back to a genus $2$ fibration that (in the standard language of genus  $2$ fibrations) has no elliptic tails. From the point of view of the strategy used in  \cite{CP}*{Section 1.5}, this allows us to embed those canonical surfaces as hypersurfaces in a toric threefold $T$, which is a $\PP(1,1,3)$-bundle over $\PP^1$, as in \cite{RR24}*{Section 3.1}. 

The only nontrivial assumption to verify, to apply the theorem of Artebani and Laface \cite{AL12}*{Theorem 2.1} to deduce the Cox ring of the surface from the Cox ring of $T$, is that the restriction map $\Cl(T)\rightarrow \Cl(S)$ is an isomorphism. This is the main difficulty. For dimensional reasons, Grothendieck--Lefschetz theorems cannot be applied here, and we need instead a Noether--Lefschetz type theorem. However, those theorems apply to ample divisors, whereas $S$ is not ample in $T$, only big and nef. 

We bypass this by contracting the unique curve of $T$ on which $S$ has degree $0$. This gives a non-simplicial toric threefold $T_0$, in which $S$ is ample and avoids the singular point, and to which the Noether--Lefschetz theorem of Ravindra and Srinivas for the divisor class group \cite{RS09}*{Theorem 1} applies.

This allows us to prove Theorem \ref{thm: Cox iii}, which we slightly reformulate here in a weaker form for better readability.
\begin{theorem*}[\bf A]
Let $S$ be the canonical model of a Horikawa surface with geometric genus $p_g$ whose canonical image is the Hirzebruch surface $\FF_r$.

If $p_g \ge 3r$ and $S$ is very general then $S$ is a Mori dream space with Cox ring of the form 
\[
{\mathbb C}[t_0,t_1,x_0,x_1,z]/(z^2-f)
\]
with grading as follows
\[
\begin{array}{c|ccccc}
 & t_0,t_1 & x_0 & x_1 & z & z^2-f \\ \hline
\deg & \delta^*\Gamma & \delta^*(\Gamma_\infty+r\Gamma) & \delta^*\Gamma_\infty & \delta^*(3\Gamma_\infty+a\Gamma) & \delta^*(6\Gamma_\infty+2a\Gamma)
\end{array}
\]
with $a=\frac{p_g+2+3r}{2}$.
\end{theorem*}

We recall here that by Horikawa's description $p_g$ and $r$ have the same parity, so $a$ is integral. 

In the next case $p_g=3r-2$ we obtain, using the method in \cite{Picard number of a fibred Mori dream surface} (stated there for smooth surfaces, generalized here to the normal $\QQ-$Gorenstein case), a totally opposite result, Proposition \ref{prop: 3r-2}. We simplify that result here as follows:
\begin{theorem*}[\bf B]
Let $S$ be the canonical model of a Horikawa surface with geometric genus $p_g$ whose canonical image is the Hirzebruch surface $\FF_r$.

If $p_g=3r-2$ and $S$ is general, then its pseudo-effective cone $\psEff(S)$ is not polyhedral, and therefore $S$ is not a Mori dream space.
\end{theorem*}
For $p_g \le 3r-4$ the branch curve of the canonical map contains the negative section $\Gamma_\infty$ of $\FF_r$, and its preimage is twice a curve $R_\infty$. In this case the first method can be recovered by changing the toric threefold: following an idea in \cite{AHL10}*{Proposition 6.4}, we embed these surfaces in a $\PP(1,2,5)$-bundle over $\PP^1$, one of whose coordinates cuts $R_\infty$. We obtain Theorem \ref{thm: Cox Gamma infty}, which we reformulate here in a weaker form.
\begin{theorem*}[\bf C]
Let $S$ be the canonical model of a Horikawa surface with geometric genus $p_g$ whose canonical image is the Hirzebruch surface $\FF_r$.

If $p_g \le 3r-4$ and $S$ is very general then $S$ is a Mori dream space with Cox ring of the form 
\[
{\mathbb C}[t_0,t_1,x_0,y,w]/(w^2-f'(t_0,t_1,x_0,y^2))
\]
with grading as follows
\[
\begin{array}{c|ccccc}
 & t_0,t_1 & x_0 & y & w & w^2-f' \\ \hline
\deg & \delta^*\Gamma & r\delta^*\Gamma+2R_\infty & R_\infty & a\delta^*\Gamma+5R_\infty & 2a\delta^*\Gamma+10R_\infty
\end{array}
\]
with $a=\frac{p_g+2+3r}{2}$.
\end{theorem*}
The same holds, more generally, for the very general surface among those whose branch curve contains $\Gamma_\infty$, for every value of $p_g$.

There are a few exceptional Horikawa surfaces whose canonical image is not a Hirzebruch surface, only for $p_g\le6$. The method works for them. We compute the Cox ring of the very general ones in Section \ref{sec: type 12}.

\subsection*{Acknowledgments} I am indebted to M. Artebani, S. Coughlan, F. Fallucca, A. Grassi, A. Laface,  A. Petracci and F. Polizzi for several enlightening discussions on the topic: without those conversations I would not have been able to prove these results. I'm also grateful to the organizers of the conference {\it Algebraic Geometry on Easter Island} (december 2026) where I have presented the first results of this paper: the comments of the participant helped me a lot in improving these results: in particular, Artebani suggested me there to use \cite{AHL10} to compute the Cox ring in the case $p_g \le 3r-4$.  
I am a member of G.N.S.A.G.A. of I.N.d.A.M.

\subsection*{Use of AI tools} This paper was written with substantial help from the AI assistant Claude (Anthropic), used interactively in November and December 2026. Under the author's direction, Claude worked out and drafted the details of several arguments, in particular the toric computations in Sections~\ref{sec: type 3} and~\ref{sec: Gamma infty}; it also revised the exposition. The author has checked all statements and proofs, and takes full responsibility for the content of the paper.


\subsection*{Notation}
In this note, the Hirzebruch surface $\FF_r$, $r\ge 1$, is the unique, up to isomorphism, ruled surface $\FF_r \rightarrow \PP^1$ with a section $\Gamma_\infty$ having self-intersection $-r$. We denote by $\Gamma$ the class of a fibre of its ruling. 

The Hirzebruch surface $\FF_0$ is the product $\PP^1 \times \PP^1$: here we denote by $\Gamma$ the fibre of a ruling and by $\Gamma_\infty$ a section of self-intersection zero, that is a chosen fibre of the other ruling.

A surface is an algebraic variety of dimension $2$. All surfaces of general type in this note have at worst canonical singularities, also known as ADE singularities. Their geometric genus $p_g(S)$ is the dimension of the space of the global sections $H^0(S, K_S)$.

A canonical surface is the canonical model of a surface of general type. In other words, it is a surface whose singularities are at worst canonical, and whose canonical class $K_S$ is ample.

\section{The Horikawa surfaces}\label{sec: preliminaries}
The following is the well-known classification of the minimal models of surfaces of general type with $K^2=2p_g-4$  in  \cite{Hor76}*{Theorem 1.6}. 
 
 \begin{theorem}\label{thm: Horikawa}
The minimal surfaces of general type with $K^2=2p_g-4$ are the minimal resolutions of the singularities of double coverings $\delta \colon S' \rightarrow W$ branched on a curve $B \subset W$ with at worst simple singularities, where the pair $(W,B)$ is one of the following
\begin{enumerate}[(i)]
\item $W=\PP^2$ and $B$ of degree $8$ ($p_g=3$); 
\item $W=\PP^2$ and $B$ of degree $10$ ($p_g=6$); 
\item $W=\FF_r$ and $B$ in the linear system $|6\Gamma_\infty+(p_g(S' )+2+3r)\Gamma|$, where $p_g(S' ) \ge \max (r+4,2r-2)$ and $p_g(S' )-r$ is even;
\item  $W=\FF_{p_g(S')-2}$ and $B$ in the linear system $|6\Gamma_\infty+4(p_g(S' )-1)\Gamma|$, where $p_g(S' )=4,5$ or $6$.
\end{enumerate}
\end{theorem}

Horikawa's work \cite{Hor76} studies mainly the deformations of these surfaces, showing that for each fixed value of the deformation invariant $p_g \ge 3$ there are exactly one or two deformation types of these surfaces, depending on whether $K^2$ is divisible by $8$. 

In modern terms, to study the deformations of varieties of general type, it is more common to consider the canonical models and their moduli space (see \cite{Gies} for canonical models of dimension $2$ and \cite{Kollar} for higher dimensional canonical models). 

It is easy (and known to the experts of the field, compare {\it e.g.} \cite{RR24}*{\S 3.3}, \cite{Jingshan Chen}*{Theorem 4.1 and Table 1}) to reinterpret Horikawa's classification in these terms. For the convenience of the reader we report here the result with a sketch of the proof. 

\begin{corollary}\label{cor: Horikawa canonical models}
The canonical models $S$ of surfaces of general type with $K^2_S=2p_g(S)-4$ are the surfaces in the following list  
\begin{enumerate}[(i)]
\item double coverings $\delta \colon S \rightarrow \PP^2$ branched on a curve $B \subset \PP^2$ of degree $8$ with at worst simple singularities ($p_g=3$); 
\item double coverings $\delta \colon S \rightarrow \PP^2$ branched on a curve $B \subset \PP^2$ of degree $10$ with at worst simple singularities ($p_g=6$); 
\item double coverings $\delta \colon S \rightarrow \FF_r$ branched on a curve $B \subset \FF_r$ in the linear system $|6\Gamma_\infty+(p_g(S)+2+3r)\Gamma|$, with at worst simple singularities, where $p_g(S) \ge \max (r+4,2r-2)$ and $p_g(S)-r$ is even;
\item  hypersurfaces of degree $4p_g-4$ in the weighted projective space $\PP(1,1,p_g-2,2p_g-2)$ ($p_g=4,5,6$), not passing through the point $(0:0:0:1)$, with at worst canonical singularities. 
\end{enumerate}
\end{corollary}
\begin{proof}
The standard formulas for double covers show that, in the cases (i), (ii) and (iii) of Theorem \ref{thm: Horikawa} the canonical class of the surface $S'$ is the pull-back of an ample class on $W$, so it is ample. As the singularities of $S'$ are at worst canonical, $S'$ is a canonical model. 

In case (iv) the canonical class of  $S'$ is the pull-back of a nef class on $W$ that intersects trivially only one curve, the negative section $\Gamma_\infty$: so  $\delta^{-1} (\Gamma_\infty)$ is contracted by the map from $S'$ to its canonical model. The curve  $\delta^{-1} (\Gamma_\infty)$ is as follows:
\begin{itemize}
\item[$p_g=4$:] if $\Gamma_\infty\not\subset B$, two disjoint smooth rational curves in the smooth locus of $S'$ with self-intersection $(-2)$; if $\Gamma_\infty\subset B$, a single rational curve through the singular points of $S'$ over the intersection of $\Gamma_\infty$ with the rest of $B$ (two points of type $A_1$ if the intersection is transversal);
\item[$p_g=5$:] a single rational curve through a singular point of $S'$ of type $A_1$: the strict transform of it on the minimal resolution of the singularity is a smooth rational curve with self-intersection $(-2)$ intersecting the exceptional divisor transversally in a point;
\item[$p_g=6$:] a single smooth rational curve with self-intersection $(-2)$ in the smooth locus of $S'$.
\end{itemize}
It follows that in all cases we can contract $\delta^{-1} (\Gamma_\infty)$ obtaining a surface $S$ with canonical singularities, the image of $\delta^{-1} (\Gamma_\infty)$ being either two singular points of type $A_1$, or a single singular point: of type $A_1$ for $p_g=6$, of type $A_2$ for $p_g=5$, and of type $A_3$ or $D_n$ for $p_g=4$ and $\Gamma_\infty\subset B$ (see \cite{Jingshan Chen}*{Table 1}). Its canonical class is ample, so $S$ is the canonical model.

The double cover $\delta$ induces a finite map of degree $2$ from $S$ onto the cone over the rational normal curve of degree $p_g-2$, that is the weighted projective space $\PP(1,1,p_g-2)$, and the canonical class of $S$ is the pull-back of ${\mathcal O}_{\PP(1,1,p_g-2)}(p_g-2)$. 

The theory of the double covers allows us to write down explicitly the ring $\sR:=\bigoplus_d H^0( {\mathcal O_S} (d))$, where $ {\mathcal O_S} (d)$ is 
the pull-back of ${\mathcal O}_{\PP(1,1,p_g-2)}(d)$,  obtaining the ring ${\mathbb C}[x_0,x_1,y,w]/(f)$ where $\deg x_0=\deg x_1=1$, $\deg y=p_g-2$, $\deg w=2p_g-2$ and $f=w^2-g(x_0,x_1,y)$ is homogeneous of degree $4p_g-4$.  The canonical ring of $S$ is the subring $\bigoplus_j H^0( {\mathcal O_S} (j(p_g-2)))$ of $\sR$. Since a canonical model is isomorphic to the $\Proj$ of its canonical ring, and the $\Proj$ of this subring is $\Proj\sR$, we find the stated description.

Conversely, every surface as listed has at worst canonical singularities by assumption, its canonical class is ample (being the pull-back of an ample class of $\PP^2$, $\FF_r$ or $\PP(1,1,p_g-2)$) and a straightforward direct computation gives $K^2=2p_g-4$. 
\end{proof}

Corollary \ref{cor: Horikawa canonical models} partitions the moduli space of the canonical models of Horikawa surfaces into unirational strata that we denote as follows:
\begin{enumerate}
\item[] $\sM^{(i)}_3$ the family of the canonical models of type (i); 
\item[] $\sM^{(ii)}_6$ the family of the canonical models of type (ii); 
\item[] $\sM^{(iii)}_{g,r}$ the family of the canonical models of type (iii) with geometric genus $p_g=g$ arising as double covers of $\FF_r$ (here $p_g(S) \ge \max (r+4,2r-2)$ and $p_g(S)-r$ is even); 
\item[] $\sM^{(iv)}_4$, $\sM^{(iv)}_5$ and $\sM^{(iv)}_6$ the families of the canonical models of type (iv) with geometric genus $p_g$ respectively equal to $4$, $5$ or $6$. 
\end{enumerate}

Horikawa's work shows that the open strata are the strata $\sM^{(i)}_3$, $\sM^{(ii)}_6$, $\sM^{(iii)}_{g,0}$, $\sM^{(iii)}_{g,1}$ and finally $\sM^{(iii)}_{2r-2,r}$ when $r$ is even (which implies that $K^2$ is divisible by $8$)
 and $r \ge 6$.

\section{The Cox ring of a very general Horikawa surface of type (iii) with $p_g\geq 3r$}\label{sec: type 3}

In this section and in the next two we study the Cox ring of the surfaces of type (iii) of Corollary \ref{cor: Horikawa canonical models}. In this section we introduce the notation and we compute the Cox ring of the very general surface in each stratum with $p_g \ge 3r$.

Throughout this section and the next two we fix two integers $p_g \geq 4$ and $r \geq 0$ such that $p_g \equiv r \mod 2$ and $p_g \geq \max(r+4,2r-2)$, and we consider the positive integer
\[
a:=\frac{p_g+2+3r}{2}.
\]
The branch curves of the surfaces of type (iii) with geometric genus $p_g$ on $\FF_r$ are the curves in $|6\Gamma_\infty+2a\Gamma|$, and
\[
B\cdot \Gamma_\infty=2a-6r=p_g-3r+2.
\]

We use multi-index notation for the variables $t_0,t_1$: for $\alpha=(\alpha_0,\alpha_1)\in \NN^2$ we set $t^\alpha:=t_0^{\alpha_0}t_1^{\alpha_1}$ and $|\alpha|:=\alpha_0+\alpha_1$.

We use the standard toric description of $\FF_r$ (see \cite{CLS11}*{Examples 3.1.16 and 4.1.8}). Its Cox ring is ${\mathbb C}[t_0,t_1,x_0,x_1]$, graded by $\ZZ^2$ by
\begin{align*}
\deg t_0&=\deg t_1=(1,0),&\deg x_0&=(r,1),&\deg x_1&=(0,1),
\end{align*}
with irrelevant ideal $(t_0,t_1)\cap(x_0,x_1)$. The curves $\{t_i=0\}$ are fibres $\Gamma$, $\{x_1=0\}$ is the negative section $\Gamma_\infty$, and $\{x_0=0\}$ is a section in $|\Gamma_\infty+r\Gamma|$ disjoint from it. We identify $\Cl(\FF_r)=\Pic(\FF_r)$ with $\ZZ^2$ by $(u,v)\mapsto u\Gamma+v\Gamma_\infty$. Then $H^0(\FF_r,\sO_{\FF_r}(u\Gamma+v\Gamma_\infty))$ is the vector space of homogeneous polynomials of degree $(u,v)$ \cite{CLS11}*{Proposition 5.4.1}. In particular every $f\in H^0(\FF_r,\sO_{\FF_r}(6\Gamma_\infty+2a\Gamma))$ can be written uniquely as
\begin{equation}\label{eq: f}
f=\sum_{i=0}^{6} f_i(t_0,t_1)\,x_0^ix_1^{6-i}, \qquad \deg f_i=2a-ri \geq 2a-6r.
\end{equation}

Let $\sR:={\mathbb C}[t_0,t_1,x_0,x_1,z]$, graded by $\ZZ^2$ by
\begin{equation}\label{eq: grading}
\begin{array}{c|ccccc}
 & t_0 & t_1 & x_0 & x_1 & z \\ \hline
\deg & (1,0) & (1,0) & (r,1) & (0,1) & (a,3)
\end{array}
\end{equation}
and let $J:=(t_0,t_1)\cap(x_0,x_1,z)$. In the lattice $N:=\ZZ^3$ consider the vectors
\begin{gather*}
u_{t_0}=(1,-r,-a),\qquad u_{t_1}=(-1,0,0),\\ u_{x_0}=(0,1,0),\qquad u_{x_1}=(0,-1,-3),\qquad u_z=(0,0,1),
\end{gather*}
and let $\Sigma$ be the fan whose maximal cones are the six cones
\[
\langle u_{t_i},u_{x_0},u_{x_1}\rangle,\quad \langle u_{t_i},u_{x_0},u_{z}\rangle,\quad \langle u_{t_i},u_{x_1},u_{z}\rangle, \qquad i=0,1.
\]
We denote by $T:=X_\Sigma$ the corresponding toric variety, and by $D_\rho$ the torus invariant divisor corresponding to the ray generated by $u_\rho$, $\rho\in \{t_0,t_1,x_0,x_1,z\}$.

\begin{lemma}\label{lem: T}\leavevmode
\begin{enumerate}[(a)]
\item $T$ is a projective simplicial toric variety. Its Cox ring is $\sR$ with the grading \eqref{eq: grading} and irrelevant ideal $J$; in particular $\Cl(T)\cong \ZZ^2$, the class of $D_\rho$ being the degree of the variable $\rho$.
\item $T$ is smooth outside the curve $\fs_3:=\{x_0=x_1=0\}$.
\item The rational map $q\colon T \dashrightarrow \FF_r$, $(t_0,t_1,x_0,x_1,z)\mapsto(t_0,t_1,x_0,x_1)$, is regular on $T\setminus \fs_3$, and identifies $T\setminus \fs_3$ with the total space of the line bundle $L:=\sO_{\FF_r}(3\Gamma_\infty+a\Gamma)$. Under this identification, $z$ is the tautological section of $q^*L$.
\item The maps $\Cl(T) \rightarrow \Cl(T\setminus \fs_3) \xleftarrow{\ q^*\ } \Cl(\FF_r)$ are isomorphisms, and the resulting isomorphism $\Cl(T)\cong \Cl(\FF_r)$ is the identity of $\ZZ^2$ in the identifications above.
\end{enumerate}
\end{lemma}

\begin{proof}
(a) Projecting $N$ to the first coordinate, $u_{t_0},u_{t_1}$ map to $\pm1$, while $u_{x_0},u_{x_1},u_z$ lie in the kernel, where they span the fan of $\PP(1,1,3)$. So $\Sigma$ is the fan of a $\PP(1,1,3)$-bundle over $\PP^1$; in particular it is complete and simplicial. The degree map $\ZZ^5\rightarrow\ZZ^2$ defined by \eqref{eq: grading} is surjective, and its kernel is spanned by the rows $(1,-1,0,0,0)$, $(-r,0,1,-1,0)$, $(-a,0,0,-3,1)$ of the matrix with columns $u_\rho$; so the Cox ring of $T$ is $\sR$ with this grading \cite{CLS11}*{Theorem 4.1.3}. The irrelevant ideal is generated by the monomials $t_ix_j$ and $t_iz$, so its radical is $J$. Finally, for $k>\max(0,3r-a)$ the divisor $kD_{t_0}+D_z$ is ample by \cite{CLS11}*{Theorem 6.1.14} (the values to be checked in the criterion are $(a+k,3)$, $(a-3r+k,3)$, $(k,1)$, each twice), so $T$ is projective.

(b) The cones $\langle u_{t_i},u_{x_j},u_z\rangle$ are smooth, while $\det(u_{t_i},u_{x_0},u_{x_1})=\pm3$. So the singular locus of $T$ is contained in the union of the orbits of the cones containing $\langle u_{x_0},u_{x_1}\rangle$, which is $\fs_3$.

(c) $T\setminus \fs_3$ is the quotient of $({\mathbb C}^2\setminus\{0\})^2\times {\mathbb C}$ by $({\mathbb C}^*)^2$, which acts freely on $({\mathbb C}^2\setminus\{0\})^2$ with quotient $\FF_r$. So $q$ makes $T\setminus \fs_3$ the line bundle associated to the character $\deg z=(a,3)$, that is $L$, with fibre coordinate $z$.

(d) The first map is an isomorphism since $\fs_3$ has codimension $2$, the second since $q$ is a line bundle \cite{Ful98}*{Theorem 3.3(a)}. On $T\setminus\fs_3$ the divisors $D_{t_i}$, $D_{x_0}$, $D_{x_1}$ are the pull-backs of the corresponding curves of $\FF_r$, and $D_z$, the zero locus of the tautological section, is linearly equivalent to $q^*L$.
\end{proof}

For $f$ as in \eqref{eq: f} we set
\[
S_f:=\{z^2=f\}\subset T, \qquad B_f:=\{f=0\} \subset \FF_r,
\]
and we denote by $\delta\colon S_f\dashrightarrow \FF_r$ the restriction of $q$.

\begin{lemma}\label{lem: S_f}
Let $f$ be such that $B_f$ has at worst simple singularities. Then:
\begin{enumerate}[(a)]
\item $S_f\cap \fs_3=\emptyset$, and $\delta\colon S_f\rightarrow \FF_r$ is the double cover branched on $B_f$.
\item Every canonical surface of type (iii) with geometric genus $p_g$ on $\FF_r$ is isomorphic to $S_f$ for some $f$ as above.
\item Under the isomorphism of Lemma~\ref{lem: T}(d), the restriction map $\Cl(T)\rightarrow \Cl(S_f)$ equals $\delta^*\colon \Cl(\FF_r)\rightarrow \Cl(S_f)$.
\end{enumerate}
\end{lemma}

\begin{proof}
(a) On $\fs_3$ we have $x_0=x_1=0$, so $f=0$ by \eqref{eq: f}, and then $z=0$. But $V(x_0,x_1,z)\subset V(J)$, so $S_f\cap \fs_3=\emptyset$. By Lemma~\ref{lem: T}(c), $S_f$ is the surface $\{z^2=f\}$ in the total space of $L$, with $f\in H^0(\FF_r,L^{\otimes 2})$. This is the standard construction of the double cover of $\FF_r$ branched on $B_f$.

(b) By Corollary~\ref{cor: Horikawa canonical models}, such a surface is the double cover of $\FF_r$ branched on a curve $B\in|6\Gamma_\infty+2a\Gamma|$ with at worst simple singularities. Since $\Pic(\FF_r)$ has no torsion, the double cover is determined by $B$. So it is $S_f$ for any equation $f$ of $B$.

(c) Since $S_f\subset T\setminus \fs_3$, the restriction factors through $\Cl(T\setminus \fs_3)$. Then use $\delta=q_{|S_f}$.
\end{proof}

The class of $S_f$ is $(2a,6)=2\deg z$, so $S_f\sim 2D_z$. The divisor $D_z$ is not ample on $T$: its degree on $\fs_3$ is zero, as $\fs_3$ does not meet the divisor $\{z=0\}$. We now contract $\fs_3$.

Let $\sigma_0:=\langle u_{t_0},u_{t_1},u_{x_0},u_{x_1}\rangle$, and let $\Sigma_0$ be the set of cones obtained from $\Sigma$ by removing the three cones containing $\langle u_{x_0},u_{x_1}\rangle$, and adding $\sigma_0$ and its faces. Let $T_0:=X_{\Sigma_0}$.

\begin{lemma}\label{lem: T0}
Assume $p_g \ge 3r$. Then:
\begin{enumerate}[(a)]
\item $\Sigma_0$ is a fan, and the identity of $N$ induces a toric morphism $\varphi\colon T\rightarrow T_0$ contracting $\fs_3$ to a point $p$ and restricting to an isomorphism $T\setminus \fs_3\rightarrow T_0\setminus\{p\}$. In particular $\varphi_*\colon\Cl(T)\rightarrow \Cl(T_0)$ is an isomorphism.
\item The Cox ring of $T_0$ is $\sR$ with the grading \eqref{eq: grading}, with irrelevant ideal $(z,t_0,t_1)\cap(z,x_0,x_1)$.
\item $D_z$ is an ample Cartier divisor on $T_0$. In particular $T_0$ is projective.
\item The ring $\bigoplus_{k \geq 0} \sR_{k(a,3)}$ is generated in degree $1$. In particular $D_z$ is very ample on $T_0$.
\end{enumerate}
\end{lemma}

\begin{proof}
(a) We have
\begin{equation}\label{eq: wall}
u_{t_0}+u_{t_1}=(0,-r,-a)=\left(\frac{a}{3}-r\right)u_{x_0}+\frac{a}{3}\,u_{x_1},
\end{equation}
and both coefficients are positive by the assumption $p_g \ge 3r$. Hence $\sigma_0$ is the union of the two cones $\langle u_{t_i},u_{x_0},u_{x_1}\rangle$, and it is strongly convex, since the linear form $(3r-2a,6,-4)$ is positive on its four rays. So $\Sigma_0$ is a complete fan refined by $\Sigma$, and the identity of $N$ induces a toric morphism $\varphi$. It maps the orbits of the three cones containing $\langle u_{x_0},u_{x_1}\rangle$, whose union is $\fs_3$, to the orbit of $\sigma_0$, which is a point $p$, and it is an isomorphism elsewhere. Since $\fs_3$ and $p$ have codimension at least $2$, $\varphi_*$ is an isomorphism on class groups.

(b) $\Sigma_0$ has the same rays as $\Sigma$, and its maximal cones are $\sigma_0$ and the four cones $\langle u_{t_i},u_{x_j},u_z\rangle$.

(c) Take $m_{\sigma_0}=0$ and
\begin{align*}
m_{\langle t_1,x_0,z\rangle}&=(0,0,-1),& m_{\langle t_0,x_0,z\rangle}&=(-a,0,-1),\\
m_{\langle t_1,x_1,z\rangle}&=(0,3,-1),& m_{\langle t_0,x_1,z\rangle}&=(3r-a,3,-1).
\end{align*}
Each $m_\sigma$ takes the value $-1$ on $u_z$, if $u_z\in\sigma$, and $0$ on the other rays of $\sigma$, so $D_z$ is Cartier. On the rays not in $\sigma$ they take the values $0>-1$ (on $u_z$, for $\sigma_0$), $(a,3)$, $(a,3)$, $(a-3r,3)$, $(a-3r,3)$, all positive by the assumption $p_g \ge 3r$. So $D_z$ is ample \cite{CLS11}*{Lemma 6.1.13(f) and Theorem 6.1.14}, and $T_0$ is projective since $\Sigma_0$ is complete.

(d) By \cite{CLS11}*{Proposition 5.4.1}, $H^0(T_0,\sO_{T_0}(kD_z))=\sR_{k(a,3)}$. Let $\mu=t^\alpha x_0^{e_0}x_1^{e_1}z^e$ be a monomial of degree $k(a,3)$, and set $j:=k-e$. Then $e_0+e_1=3j$ and $|\alpha|=ja-re_0$. Write $e_0=\sum_{l=1}^j c_l$ with $c_l\in\{0,1,2,3\}$. Then $|\alpha|=\sum_l(a-rc_l)$ with $a-rc_l\geq a-3r>0$, so
\[
\mu=z^e\prod_{l=1}^j t^{\beta_l}x_0^{c_l}x_1^{3-c_l}, \qquad |\beta_l|=a-rc_l,
\]
is a product of $k$ elements of $\sR_{(a,3)}$. Since $D_z$ is ample, this implies that it is very ample.
\end{proof}

\begin{remark}
Equivalently, $T_0=\Proj\bigoplus_k \sR_{k(a,3)}$ is the GIT quotient of ${\mathbb C}^5$ for the character $(a,3)$, which lies on the wall between the chamber of $T$ and the adjacent one. The point $p$ is the image of $\{x_0=x_1=0\}$, where all the invariants except the powers of $z$ vanish. The fan $\Sigma_0$ is not simplicial, and $T_0$ is not $\QQ$-factorial at $p$: indeed $\rho(T_0)=1$, while $\Cl(T_0)\cong\ZZ^2$. \end{remark}

By Lemma~\ref{lem: S_f}(a) and Lemma~\ref{lem: T0}(a), $\varphi$ maps $S_f$ isomorphically onto the surface $\{z^2=f\}\subset T_0$, which does not contain $p$. We still denote it by $S_f$. It is an ample Cartier divisor in $|2D_z|$ on $T_0$.

On a normal toric variety the canonical sheaf is $\omega=\sO(-\sum_\rho D_\rho)$ \cite{CLS11}*{Theorem 8.2.3}. We set $K_{T_0}:=-\sum_\rho D_\rho$. Its class is $-\sum_\rho\deg\rho=(-a-r-2,-5)$. So
\[
K_{T_0}+2D_z \in (a-r-2,1).
\]

\begin{lemma}\label{lem: gg}
Assume $p_g \ge 3r$. Then the sheaf $\sO_{T_0}(K_{T_0}+2D_z)$ is generated by its global sections.
\end{lemma}

\begin{proof} 

For the sake of simplicity set $b:=a-r-2$.

Since $K_{T_0}+2D_z\in(b,1)$, its global sections are $\sR_{(b,1)}$, and on the affine chart $U_\sigma$ its sections are $(\sR_{\hat{x}_\sigma})_{(b,1)}$, where $\hat{x}_\sigma$ is the product of the variables not corresponding to rays of $\sigma$  \cite{CLS11}*{Section 5.3}. So it suffices to show that, for each maximal $\sigma\in\Sigma_0$, $(\sR_{\hat{x}_\sigma})_{(b,1)}$ is generated over $(\sR_{\hat{x}_\sigma})_0$ by $\sR_{(b,1)}$.

If $\sigma=\langle u_{t_i},u_{x_j},u_z\rangle$, then $\hat{x}_\sigma=t_{1-i}x_{1-j}$, and the global section $x_{1-j}t_{1-i}^{c}$, where $c=b-r$ if $j=1$ and $c=b$ if $j=0$, is invertible in $\sR_{\hat{x}_\sigma}$. So it generates the whole $(\sR_{\hat{x}_\sigma})_{(b,1)}$.

If $\sigma=\sigma_0$, then $\hat{x}_\sigma=z$. Let $\mu=t^\alpha x_0^{e_0}x_1^{e_1}z^{-k}$ be a monomial in $(\sR_z)_{(b,1)}$. Then $e_0+e_1=3k+1$, so $k\geq 0$ and $e_j\geq 1$ for some $j$, and $|\alpha|=b-re_0+ka$. Set $c_0:=b-r$ and $c_1:=b$. Then $|\alpha|-c_j=ka-re_0'\geq k(a-3r)\geq 0$ by the assumption $p_g \ge 3r$, where $e_0'\leq 3k$ is the exponent of $x_0$ in $\mu/x_j$. So $\mu=(x_jt^\gamma)\cdot\mu'$ with $\gamma\leq\alpha$, $|\gamma|=c_j$, $x_jt^\gamma\in \sR_{(b,1)}$ and $\mu'\in(\sR_z)_0$.
\end{proof}

Now we need a Noether--Lefschetz type theorem for $S_f$ in $T_0$. We cannot use \cite{BG18} since $T_0$ is not $\QQ$-factorial; the version for the divisor class group in \cite{RS09} instead requires only normality.

\begin{proposition}\label{prop: NL iii}
Assume $p_g\ge 3r$. 
Then for $f$ very general in $H^0(\FF_r,\sO_{\FF_r}(6\Gamma_\infty+2a\Gamma))$ the restriction map $\Cl(T)\rightarrow \Cl(S_f)$ is an isomorphism. Equivalently,
\[
\delta^*\colon\Cl(\FF_r)\rightarrow\Cl(S_f)
\]
is an isomorphism. In particular $\Cl(S_f)=\Pic(S_f)=\ZZ\,\delta^*\Gamma\oplus\ZZ\,\delta^*\Gamma_\infty$ and $\rho(S_f)=2$.
\end{proposition}

\begin{proof}
The equivalence of the two statements is Lemma~\ref{lem: S_f}(c). For general $f$ the curve $B_f$ is smooth, since $|6\Gamma_\infty+2a\Gamma|$ is base point free for $p_g\ge 3r$. So $S_f$ is smooth and $\Cl(S_f)=\Pic(S_f)$.

We take $X:=T_0$, which is a normal projective threefold, $\sO_X(1):=\sO_{T_0}(2D_z)$, which is ample and invertible by Lemma~\ref{lem: T0}(c), and we consider the complete linear system $|\sO_X(1)|$. By Lemma~\ref{lem: T0}(d) the corresponding morphism $j\colon X\rightarrow\PP(H^0(T_0,\sO_{T_0}(2D_z))^*)$ is a closed embedding.

Ravindra and Srinivas set $K_X:=\pi_*\omega_{\tilde X}$ for a resolution of singularities $\pi\colon\tilde X\rightarrow X$. Since $T_0$ is a normal toric variety, it has rational singularities \cite{CLS11}*{Theorem 11.4.2}, so $\pi_*\omega_{\tilde X}=\omega_{T_0}$ for every resolution $\pi$ \cite{KM98}*{Theorem 5.10}. Hence $K_X=\omega_{T_0}=\sO_{T_0}(K_{T_0})$. Since $j$ is a closed embedding, $(j_*K_X)(1)$ is globally generated on $\PP(H^0(T_0,\sO_{T_0}(2D_z))^*)$ if and only if $K_X\otimes\sO_X(1)=\sO_{T_0}(K_{T_0}+2D_z)$ is globally generated on $T_0$. This holds by Lemma~\ref{lem: gg}.

So \cite{RS09}*{Theorem 1} applies.

Now set $V_1:=H^0(\FF_r,L)$ and $V_2:=H^0(\FF_r,L^{\otimes 2})$, where $L=\sO_{\FF_r}(3\Gamma_\infty+a\Gamma)$. The morphism
\[
\Phi\colon {\mathbb C}^*\times V_1\times V_2\rightarrow \sR_{(2a,6)}, \qquad (\lambda,g,f)\mapsto \lambda\left(\left(z+g\right)^2-f\right),
\]
is an isomorphism onto the open subset of $\sR_{(2a,6)}$ of the polynomials in which $z^2$ has nonzero coefficient. Every $g\in V_1$ lies in $(t_0,t_1)\cdot(x_0,x_1)$: a monomial $t^\alpha x_0^{e_0}x_1^{e_1}$ of $g$ has $e_0+e_1=3$ and $|\alpha|=a-re_0\geq a-3r>0$ by $p_g \ge 3r$. So the graded automorphism $z\mapsto z+g$ of $\sR$ preserves both irrelevant ideals. It therefore induces automorphisms $\theta_g$ of $T$ and of $T_0$, commuting with $\varphi$ and with $q$, and acting trivially on the class groups. The zero locus of $\Phi(\lambda,g,f)$ is $\theta_g^{-1}(S_f)$. So the restriction $\Cl(T_0)\rightarrow\Cl(\{(z+g)^2=f\})$ is an isomorphism if and only if $\Cl(T_0)\rightarrow\Cl(S_f)$ is.

By \cite{RS09}*{Theorem 1} the $Y\in|\sO_{T_0}(2D_z)|$ with $\Cl(T_0)\rightarrow\Cl(Y)$ not an isomorphism lie in a countable union of proper closed subsets $C_i\subsetneq|\sO_{T_0}(2D_z)|$. Let $Z_i\subsetneq{\mathbb C}^*\times V_1\times V_2$ be the preimage via $\Phi$ of the cone over $C_i$. 

Let $\mathcal B\subset V_2$ be the set of $f$ for which $\Cl(T_0)\rightarrow\Cl(S_f)$ is not an isomorphism. 
For $f\in\mathcal B$, the irreducible variety ${\mathbb C}^*\times V_1\times\{f\}$ is contained in $\bigcup_i Z_i$, so ${\mathbb C}^*\times V_1\times\{f\}\subset Z_i$ for some $i$. Hence $\mathcal B\subset\bigcup_i W_i$, where $W_i:=\{f\in V_2\mid {\mathbb C}^*\times V_1\times\{f\}\subset Z_i\}$ is closed and, since $Z_i\neq{\mathbb C}^*\times V_1\times V_2$, proper.

For $f\notin\mathcal B$, the map $\Cl(T)\rightarrow\Cl(S_f)$ is an isomorphism, since it is the composition of $\varphi_*\colon\Cl(T)\rightarrow\Cl(T_0)$ (Lemma~\ref{lem: T0}(a)) with $\Cl(T_0)\rightarrow\Cl(S_f)$, and $\varphi$ is an isomorphism in a neighbourhood of $S_f$.
\end{proof}

Now we can prove the main result of this section, using the results of Artebani and Laface in \cite{AL12}.

\begin{theorem}\label{thm: Cox iii}
Let $S$ be a canonical surface of type (iii) with geometric genus $p_g$ on $\FF_r$, so $S\cong S_f$ for $f$ as in \eqref{eq: f}. The following are equivalent:
\begin{enumerate}[(a)]
\item $\delta^*\colon\Cl(\FF_r)\rightarrow\Cl(S)$ is an isomorphism;
\item the natural map ${\mathbb C}[t_0,t_1,x_0,x_1,z]/(z^2-f)\rightarrow\Cox(S)$ is an isomorphism of graded rings, with grading as follows
\[
\begin{array}{c|ccccc}
 & t_0,t_1 & x_0 & x_1 & z & z^2-f \\ \hline
\deg & \delta^*\Gamma & \delta^*(\Gamma_\infty+r\Gamma) & \delta^*\Gamma_\infty & \delta^*(3\Gamma_\infty+a\Gamma) & \delta^*(6\Gamma_\infty+2a\Gamma)
\end{array}
\]
with $a=\frac{p_g+2+3r}{2}$.
\end{enumerate}
If $p_g\geq 3r$ these conditions hold for very general  $f$. 
 In that case $S$ is a Mori dream space.
 
If $p_g < 3r$ these conditions fail for all $f$.
\end{theorem}

\begin{proof}
If the map ${\mathbb C}[t_0,t_1,x_0,x_1,z]/(z^2-f)\rightarrow\Cox(S)$ is an isomorphism of graded rings, then the map $\Cl(T) \rightarrow \Cl(S)$ is surjective, since $\Cl(S)$ is generated by effective classes, and injective, since $\Cl(T) \cong \ZZ^2$ and $\rho(S) \ge 2$. By Lemma \ref{lem: S_f}(c), we deduce (b) $\Rightarrow$ (a).

For $p_g<3r$, by the parity condition $p_g\le 3r-2$ and then $B\cdot\Gamma_\infty=p_g+2-3r\le 0$. Then either $B \cap \Gamma_\infty=\emptyset$ or $\Gamma_\infty \subset B$. In both cases (compare Remark \ref{rem: rho 2}) $\delta^* \Gamma_\infty$ is the sum of two nonzero effective divisors. If $\delta^*$ were an isomorphism, they would be $\delta^*D'$, $\delta^*D''$ with $D',D''$ effective (as $2D'=\delta_*\delta^*D'$) and nonzero, and $D'+D''=\Gamma_\infty$. This is impossible, since $\operatorname{Eff}(\FF_r)=\langle\Gamma,\Gamma_\infty\rangle$.
So (a) (and therefore (b)) fails for $p_g<3r$.

Assume now $p_g\ge 3r$.

We apply \cite{AL12}*{Theorem 2.1} to $Z:=T$ and $X:=S_f$, using the notation of \cite{AL12}. The variety $T$ is a projective simplicial toric variety, hence a Mori dream space with Cox ring $\sR$ (Lemma~\ref{lem: T}(a)). The surface $S_f$ is a normal irreducible hypersurface of $T$, defined by $F:=z^2-f\in \sR_{(2a,6)}$. The polynomial $F$ is irreducible, since $f$ is reduced and therefore not a square. By Lemma~\ref{lem: T}(b) and Lemma~\ref{lem: S_f}(a), $S_f$ is contained in the smooth, hence factorial, locus of $T$. So the inclusion is good in the sense of \cite{AL12}*{Definition 1.1}, and condition (ii) of \cite{AL12}*{Theorem 2.1} holds trivially, since $\hat U_X=\hat X$.

Condition (i) asks that $\bar X\setminus\hat X=V(F)\cap V(J)$ has codimension at least $2$ in $\bar X=V(F)\subset{\mathbb C}^5$, which has dimension $4$. We have $V(F)\cap V(x_0,x_1,z)=V(x_0,x_1,z)$ by \eqref{eq: f}. Also, by \eqref{eq: f}, since $p_g\ge 3r$, all the $f_i$ have positive degree, so $f(0,0,x_0,x_1)=0$ and $V(F)\cap V(t_0,t_1)=V(t_0,t_1,z)$. Both have dimension $2$.

So by \cite{AL12}*{Theorem 2.1}, the natural map $\sR/(F)\rightarrow\Cox(S_f)$ is an isomorphism if and only if $\Cl(T)\rightarrow\Cl(S_f)$ is an isomorphism. By Lemma~\ref{lem: S_f}(c) the latter is (a), and the degrees in (b) are given by Lemma~\ref{lem: T}(d). 

Finally, by Proposition~\ref{prop: NL iii}, the very general $S_f$  verifies (a).
\end{proof}

\begin{remark}
The generators have a transparent geometric meaning. The zero loci of $t_0,t_1$ are the pull-backs of two fibres, which are the genus $2$ curves of the genus $2$ fibration of $S$. The zero locus of $x_1$ is $\delta^*\Gamma_\infty$, an irreducible and reduced curve: otherwise it would be the sum of two nonzero effective divisors, which is impossible when $\delta^*$ is an isomorphism, as shown in the proof of Theorem~\ref{thm: Cox iii}. The zero locus of $x_0$ is the pull-back of a section in $|\Gamma_\infty+r\Gamma|$. The zero locus of $z$ is the ramification curve $R$, and the relation $z^2=f$ is the linear equivalence $2R=\delta^*B$. In particular $\Cox(S)$ is a hypersurface ring: five generators and one relation.
\end{remark}

\begin{remark}\label{rem: rho 2}
All the surfaces satisfying condition (a) of Theorem~\ref{thm: Cox iii} have Picard number $2$: indeed $\Cl(S)\cong\ZZ^2$, and $\Pic(S)\subset\Cl(S)$ contains $\delta^*\Pic(\FF_r)$, which has rank $2$. Condition (a) of Theorem~\ref{thm: Cox iii} does not only ask $\Cl(S)$ to have rank $2$, but also that $\delta^*\Cl(\FF_r)$ is the whole $\Cl(S)$. The following elementary obstruction shows that this second requirement can fail.

\emph{If $\delta^*$ is an isomorphism, then for every curve $C\subset S$ mapped birationally onto its image $C':=\delta(C)$, the class of $C'$ is divisible by $2$ in $\Pic(\FF_r)$.} Indeed, if $C=\delta^*D$, then $C'=\delta_*C=\delta_*\delta^*D=2D$.

This obstruction is met in several situations, such as the following.
\begin{enumerate}[(1)]
\item $B=B_1+B_2$ is reducible, with the class of $B_1$ not divisible by $2$. Take as $C$ the reduced preimage $R_1$ of $B_1$, so $\delta^*B_1=2R_1$. In the presentation of Theorem~\ref{thm: Cox iii}, $f=f_1f_2$ and $z$ is not prime in $\sR/(z^2-f)$.
\item $B$ is smooth, and there is an irreducible rational curve $C'\not\subset B$, of class not divisible by $2$, such that $B_{|C'}$ is divisible by $2$ as a divisor on the normalization of $C'$ (for instance, $C'$ smooth and everywhere tangent to $B$). Then $\delta^{-1}(C')$ splits as $C+\iota(C)$, where $\iota$ is the covering involution, and $C$ maps birationally onto $C'$.
\item $\Gamma_\infty\subset B$, so $C=R_\infty$ with $\delta^*\Gamma_\infty=2R_\infty$. 
\end{enumerate}
\end{remark}

\section{The general Horikawa surface of type (iii) with $p_g=3r-2$ is not a Mori dream space}\label{sec: 3r-2}

In this section we show that the general surface of type (iii) with $p_g=3r-2$ is not a Mori dream space; in other words, its Cox ring is not finitely generated. We keep the notation of Section~\ref{sec: type 3}.

Examples of Horikawa surfaces that are not Mori dream spaces, for all $p_g\ge 4$, can be found in \cite{Picard number of a fibred Mori dream surface}*{Corollary 5.5}. Those surfaces are in $\sM_{p_g,0}^{(iii)}$ or $\sM_{p_g,1}^{(iii)}$, depending on the parity of $p_g$. More precisely, \cite{Picard number of a fibred Mori dream surface}*{Corollary 5.5} concerns minimal models and holds for all $p_g\ge 3$; the examples there are also canonical models, except for $p_g=3$, where the minimal surface constructed contains two $(-2)$-curves, and nothing is said about its canonical model. All those examples are smooth, since the proof that they are not Mori dream spaces uses \cite{Picard number of a fibred Mori dream surface}*{Theorem 3.4}, which is stated only for smooth surfaces. 
As we are working with canonical surfaces, which may be (mildly) singular, it is natural to try to generalize the method there to singular varieties. We start by showing that \cite{Picard number of a fibred Mori dream surface}*{Theorem 3.4} extends (rather trivially) to normal ${\mathbb Q}$-factorial surfaces.

We first generalize to the new setting \cite{Picard number of a fibred Mori dream surface}*{Definition 3.1}.

\begin{definition}
Let  $f \colon S \rightarrow C$ be a morphism from a normal projective surface $S$ onto a smooth projective curve $C$ whose general fibre is irreducible. For each $p \in C$, let $k_p(f)$ denote the number of irreducible components of the set-theoretic fibre $f^{-1}(p)$. We will say that the {\em virtual number of reducible fibres of $f$} is the non-negative integer 
\begin{equation}\label{eq: n(f)}
n(f):=\sum_{p \in C} \left( k_p(f)-1 \right).
\end{equation}
\end{definition}
Note that the hypotheses imply that the general fibre is smooth and irreducible, so the sum in \eqref{eq: n(f)} is a finite sum.

We will use the following, a minor generalization of \cite{Picard number of a fibred Mori dream surface}*{Theorem 3.4} (compare also \cite{Cas20}*{Corollary 2.16} and \cite{CLTU23}*{Remark 2.4}).

\begin{theorem}
Let $S$ be a normal projective ${\mathbb Q}$-factorial surface with a fibration $f \colon S \rightarrow C$ onto a smooth projective curve $C$. If $\psEff (S)$ is polyhedral, then the Picard number $\rho(S)$ of $S$ equals $n(f)+2$.
\end{theorem}
\begin{proof}
If $S$ is smooth this is \cite{Picard number of a fibred Mori dream surface}*{Theorem 3.4}.

The proof of \cite{Picard number of a fibred Mori dream surface}*{Theorem 3.4} works also if $S$ is only normal and ${\mathbb Q}$-factorial, except at two points where results stated for smooth surfaces are used. We fix them through a resolution of the singularities $\pi\colon \tilde S\rightarrow S$. Since $S$ is ${\mathbb Q}$-factorial, the pull-back $\pi^*\colon N^1(S)\rightarrow N^1(\tilde S)$ is defined, maps effective classes to effective classes, and $\pi_*\pi^*=\mathrm{id}$.

In the proof of \cite{Picard number of a fibred Mori dream surface}*{Proposition 3.3}, \cite{Har77}*{Corollary V.1.8} is applied to a divisor $D$ with $D^2>0$ and $hD>0$: apply it instead to $\pi^*D$ on $\tilde S$, with the ample divisor $\pi^*(mh)-E$ for a suitable $\pi$-exceptional $E$ and $m \gg 0$ (note $E\cdot\pi^*D=0$), and push forward.

The proof of \cite{Picard number of a fibred Mori dream surface}*{Theorem 3.4} invokes
\cite{DJV13}*{Theorem 5.7}, which is stated for smooth varieties, to obtain the equality
\begin{equation}\label{eq: equality of cones}
\psEff (S) \cap \ker f_* =\RR_{\ge 0} \cdot e +\RR_{\ge 0} \cdot e_1 + \ldots +\RR_{\ge 0} \cdot e_m.
\end{equation}
The inclusion $\supseteq$ is obvious. Conversely, let $\alpha\in\psEff(S)\cap\ker f_*$, and set $\tilde f:=f\circ\pi$. Then $\pi^*\alpha$ is pseudo-effective and $\tilde f_*\pi^*\alpha=f_*\pi_*\pi^*\alpha=f_*\alpha=0$. By \cite{DJV13}*{Theorem 5.7}, applied to the smooth surface $\tilde S$, $\pi^*\alpha$ belongs to the closed convex cone spanned by the classes of the irreducible components of the fibres of $\tilde f$. Each of them is mapped by $\pi_*$ either to $0$ (if it is $\pi$-exceptional) or to a positive multiple of $e$ or of some $e_i$. So $\alpha=\pi_*\pi^*\alpha$ belongs to the right hand side of \eqref{eq: equality of cones}.
\end{proof}

Since the pseudo-effective cone $\psEff (S)$ of every Mori dream surface is rational polyhedral, we obtain the following.
\begin{corollary}\label{cor: crit normal}
Let $S$ be a normal projective ${\mathbb Q}$-factorial surface (for example a surface with rational singularities) with a fibration $f \colon S \rightarrow C$ onto a smooth projective curve $C$.

If 
\[
\rho(S) > n(f)+2
\]
then $\psEff (S)$ is not polyhedral, and hence $S$ is not a Mori dream space.
\end{corollary}

Now we can prove
\begin{proposition}\label{prop: 3r-2}
Let $r \geq 3$, and let $S$ be a surface in $\sM^{(iii)}_{3r-2,r}$. Let $B$ be the branch curve of the
double cover $S \rightarrow \FF_r$.
Assume
\begin{enumerate}[(a)]
\item $\Gamma_\infty\not\subset B$;
\item for every fibre $\Gamma$ of the ruling, $\Gamma\not\subset B$ and $B_{|\Gamma}$ is not divisible by $2$ in $\operatorname{Div}(\Gamma)$.
\end{enumerate}
Then $\psEff(S)$ is not polyhedral, and $S$ is not a Mori dream space. Conditions (a) and (b) define a nonempty Zariski open subset of $\sM^{(iii)}_{3r-2,r}$; in particular the general surface in $\sM^{(iii)}_{3r-2,r}$ is not a Mori dream space.
\end{proposition}
\begin{proof}  We know that $B\in|6\Gamma_\infty+6r\Gamma|$. 
$B$ has at worst simple singularities, so $S$ has rational singularities and is normal and ${\mathbb Q}$-factorial. Let $f\colon S\rightarrow \PP^1$ be the composition of $\delta$ with the ruling; its fibres $\delta^{-1}(\Gamma)$ are connected, since $B\cdot\Gamma=6>0$. As $B\cdot\Gamma_\infty=0$, (a) gives $B\cap\Gamma_\infty=\emptyset$, so $\delta^{-1}(\Gamma_\infty)=\Gamma'\sqcup\Gamma''$, two smooth rational curves in the smooth locus of $S$, exchanged by the covering involution $\iota$, with $\Gamma'^2=\Gamma''^2=-r$ and $\Gamma'\cdot\Gamma''=0$. If $\rho(S)=2$, then $\NS(S)\otimes\QQ=\delta^*\NS(\FF_r)\otimes\QQ$, on which $\iota$ acts trivially, so $\Gamma'\equiv\Gamma''$ and $-r=\Gamma'^2=\Gamma'\cdot\Gamma''=0$, a contradiction. So $\rho(S)\geq 3$. By (b), each fibre $\delta^{-1}(\Gamma)$ is a double cover of $\Gamma\cong\PP^1$ branched on a divisor which is not divisible by $2$, hence irreducible: $n(f)=0$. So $\rho(S)>n(f)+2$, and Corollary~\ref{cor: crit normal} applies.

Condition (a) is clearly open. The set of pairs $(B,\Gamma)$ with $\Gamma\subset B$ or $B_{|\Gamma}$ divisible by $2$ is closed in $|6\Gamma_\infty+6r\Gamma|\times\PP^1$, and $\PP^1$ is proper, so (b) is open too. Both hold for the smooth curve $B$ of \cite{Picard number of a fibred Mori dream surface}*{Lemma 5.3}, with the parameters denoted there by $(a,b,n)$ equal to $(0,3,r)$.
\end{proof}

\begin{remark}\label{rem: torsion}
Condition (b) cannot simply be dropped. Assume (a), and let $\Gamma'_\eta,\Gamma''_\eta$ be the restrictions of $\Gamma',\Gamma''$ to the generic fibre $S_\eta$ of $f$. The proof above only uses that $\Gamma'-\Gamma''$ is not in the span of the classes of the components of the fibres, which forces $\rho(S)\geq n(f)+3$. This holds if and only if $\Gamma'_\eta-\Gamma''_\eta$ is not a torsion point of the Jacobian of $S_\eta$. Indeed, if $N(\Gamma'_\eta-\Gamma''_\eta)=\operatorname{div}(\psi)_{|S_\eta}$, then $N(\Gamma'-\Gamma'')-\operatorname{div}(\psi)$ is vertical. Conversely, if $N(\Gamma'-\Gamma'')\equiv V$ with $V$ vertical, then $N(\Gamma'-\Gamma'')\sim V$ on the minimal resolution of $S$, which is simply connected and contains $\Gamma',\Gamma''$; restricting to $S_\eta$ gives $N(\Gamma'_\eta-\Gamma''_\eta)\sim0$. So the conclusion of Proposition~\ref{prop: 3r-2} also holds when (b) fails, provided $\Gamma'_\eta-\Gamma''_\eta$ is not torsion; but this is not always the case.

For instance take $B=\{P^2+u\,x_1^6=0\}$ with $P\in{\mathbb C}[t_0,t_1,x_0,x_1]$ homogeneous of degree $(3r,3)$ and $u\in{\mathbb C}[t_0,t_1]$ of degree $6r$, both general. Let $p_3\in{\mathbb C}^*$ be the coefficient of $x_0^3$ in $P$. The coefficient of $x_0^6$ in the equation of $B$ is $p_3^2\neq0$, so (a) holds; $B$ is smooth by Bertini, since the linear system spanned by $P^2$ and $x_1^6\,{\mathbb C}[t_0,t_1]_{6r}$ is base point free (on $\{x_1=0\}$ we have $P=p_3x_0^3$). On $S$ we have $(z-P)(z+P)=u\,x_1^6$, so the rational function $(z-P)/(z+P)$ has divisor $6(\Gamma'-\Gamma'')+V$, where $V$ is supported on the $6r$ fibres over the zeros of $u$, each splitting as $\{z=P\}\cup\{z=-P\}$. These are the only reducible fibres: if $u(t)\neq0$ and $B_{|\Gamma}=Q^2$, then $(Q-P)(Q+P)=u(t)x_1^6$ forces $Q\pm P\in{\mathbb C}\,x_1^3$, so $P_{|\Gamma}\in{\mathbb C}\,x_1^3$, contradicting $p_3\neq 0$. So $n(f)=6r$, $6(\Gamma'_\eta-\Gamma''_\eta)\sim 0$, and the argument above does not apply. We do not know whether these surfaces are Mori dream spaces.
\end{remark}

\begin{remark}
If $p_g\leq 3r-4$, then $B\cdot\Gamma_\infty<0$, so $B=\Gamma_\infty+B'$ and $\delta^*\Gamma_\infty=2R_\infty$. The class of $R_\infty$ is not in the image of $\delta^*$: $\delta_*\delta^*$ is multiplication by $2$ on the torsion free group $\Cl(\FF_r)$, and $\Gamma_\infty$ is not divisible by $2$. Correspondingly, $x_1$ is not prime in the ring of Theorem~\ref{thm: Cox iii}(b). This includes the general surface of the special component when $K^2_S\equiv0\mod 8$. These surfaces are studied in Section~\ref{sec: Gamma infty}, by means of a different toric embedding.
\end{remark}

\section{The Cox ring of a very general Horikawa surface of type (iii) with $p_g\leq 3r-4$}\label{sec: Gamma infty}

We keep the notation of Section~\ref{sec: type 3}. In this section we consider the surfaces of type (iii) whose branch curve contains the negative section: $B=\Gamma_\infty+B'$ with $B'\in|5\Gamma_\infty+2a\Gamma|$. Since $B$ is reduced, $\Gamma_\infty\not\subset B'$, so
\[
d:=B'\cdot\Gamma_\infty=2a-5r=p_g+2-2r\geq 0.
\]
The only assumption we use in this section is that $\Gamma_\infty$ is a component of the branch curve. For $p_g\le 3r-4$ this holds for every surface of type (iii) on $\FF_r$, since $B\cdot\Gamma_\infty<0$; this includes the open strata $\sM^{(iii)}_{2r-2,r}$, $r$ even, where $d=0$. But the assumption holds also for some surfaces with $p_g\geq 3r-2$. Indeed, by \eqref{eq: f}, $\Gamma_\infty\subset B$ if and only if $f_6=0$, and $\deg f_6=p_g+2-3r$. So for $p_g=3r-2$ these surfaces form a closed subset of codimension $1$ of $\sM^{(iii)}_{3r-2,r}$, the locus where condition (a) of Proposition~\ref{prop: 3r-2} fails, and for $p_g\geq 3r$ they form a closed subset of higher codimension of $\sM^{(iii)}_{p_g,r}$. All the results of this section apply to these surfaces too.

We denote by $R_\infty$ the reduced preimage of $\Gamma_\infty$, so $\delta^*\Gamma_\infty=2R_\infty$. By Remark~\ref{rem: rho 2}(3), $\delta^*$ is not an isomorphism, so the Cox ring of these surfaces is not the one in Theorem~\ref{thm: Cox iii}. We show that the method of Section~\ref{sec: type 3} still works, if we replace $T$ by a different toric threefold, in which a square root $y$ of $x_1$ is a coordinate. The idea of adjoining to the Cox ring a square root of the equation of a rational component of the branch locus comes from \cite{AHL10}*{Proposition 6.4}, where it is used for double covers that are K3 surfaces.

The equations of the curves $\Gamma_\infty+B'$ are the $f=x_1f'$ with $f' \in H^0(\FF_r,\sO_{\FF_r}(5\Gamma_\infty+2a\Gamma))$,
\begin{equation}\label{eq: f'}
f'=\sum_{i=0}^{5} g_i(t_0,t_1)\,x_0^ix_1^{5-i}, \qquad \deg g_i=2a-ri \geq d,
\end{equation}
and $g_5\neq 0$ since $\Gamma_\infty\not\subset B'$. For such an $f'$ we set
\[
\tilde f:=f'(t_0,t_1,x_0,y^2)=\sum_{i=0}^{5} g_i(t_0,t_1)\,x_0^iy^{10-2i}\in {\mathbb C}[t_0,t_1,x_0,y].
\]

Let $\sR':={\mathbb C}[t_0,t_1,x_0,y,w]$, graded by $\ZZ^2$ by
\begin{equation}\label{eq: grading'}
\begin{array}{c|ccccc}
 & t_0 & t_1 & x_0 & y & w \\ \hline
\deg & (1,0) & (1,0) & (r,2) & (0,1) & (a,5)
\end{array}
\end{equation}
and let $J':=(t_0,t_1)\cap(x_0,y,w)$. So $\tilde f \in \sR'_{(2a,10)}$. In the lattice $N=\ZZ^3$ consider the vectors
\begin{gather*}
u'_{t_0}=(1,-r,-a),\qquad u'_{t_1}=(-1,0,0),\\ u'_{x_0}=(0,1,0),\qquad u'_{y}=(0,-2,-5),\qquad u'_w=(0,0,1),
\end{gather*}
and let $\Sigma'$ be the fan whose maximal cones are the six cones
\[
\langle u'_{t_i},u'_{x_0},u'_{y}\rangle,\quad \langle u'_{t_i},u'_{x_0},u'_{w}\rangle,\quad \langle u'_{t_i},u'_{y},u'_{w}\rangle, \qquad i=0,1.
\]
We denote by $T':=X_{\Sigma'}$ the corresponding toric variety, by $D'_\rho$ the torus invariant divisor corresponding to the ray generated by $u'_\rho$, and by
\[
\fs_5:=\{x_0=y=0\}, \qquad \fs_2:=\{y=w=0\}
\]
two of its torus invariant curves.

\begin{lemma}\label{lem: T'}\leavevmode
\begin{enumerate}[(a)]
\item $T'$ is a projective simplicial toric variety. Its Cox ring is $\sR'$ with the grading \eqref{eq: grading'} and irrelevant ideal $J'$; in particular $\Cl(T')\cong \ZZ^2$, the class of $D'_\rho$ being the degree of the variable $\rho$.
\item $T'$ is smooth outside the curves $\fs_5$ and $\fs_2$.
\end{enumerate}
\end{lemma}

\begin{proof}
(a) The proof is the same as that of Lemma~\ref{lem: T}(a), with the following changes. The vectors $u'_{x_0},u'_{y},u'_w$ satisfy $2u'_{x_0}+u'_y+5u'_w=0$, so they span the fan of $\PP(2,1,5)$, and $\Sigma'$ is the fan of a $\PP(2,1,5)$-bundle over $\PP^1$. The kernel of the degree map defined by \eqref{eq: grading'} is spanned by $(1,-1,0,0,0)$, $(-r,0,1,-2,0)$, $(-a,0,0,-5,1)$. The irrelevant ideal is generated by the monomials $t_ix_0$, $t_iy$ and $t_iw$. Finally, the divisor $D'_w$ is not Cartier, so for the projectivity we use $kD'_{t_0}+2D'_w$, which is Cartier and ample for all $k>0$: the values to be checked in the criterion are $k$, $2$, $2a+k$, $10$, $d+k$, $5$.

(b) We have $\det(u'_{t_i},u'_{x_0},u'_w)=\pm1$, $\det(u'_{t_i},u'_{x_0},u'_y)=\pm5$ and $\det(u'_{t_i},u'_{y},u'_w)=\pm2$. So the singular locus of $T'$ is contained in the union of the orbits of the cones containing $\langle u'_{x_0},u'_{y}\rangle$ or $\langle u'_{y},u'_{w}\rangle$, which is $\fs_5\cup\fs_2$.
\end{proof}

For $f'$ as in \eqref{eq: f'} we set
\[
F':=w^2-\tilde f \in \sR'_{(2a,10)}, \qquad S'_{f'}:=\{F'=0\}\subset T'.
\]

\begin{lemma}\label{lem: S'}
Let $f'$ be such that $B_f$, $f=x_1f'$, has at worst simple singularities. Then:
\begin{enumerate}[(a)]
\item $F'$ is irreducible, $S'_{f'}\cap \fs_5=\emptyset$, and $S'_{f'}\cap \fs_2$ is finite.
\item The map $(t_0,t_1,x_0,y,w)\mapsto(t_0,t_1,x_0,y^2,yw)$ induces a morphism $\Theta\colon T'\setminus \fs_5\rightarrow T\setminus\fs_3$, which restricts to an isomorphism $S'_{f'}\rightarrow S_f$.
\item Identifying $S'_{f'}$ with $S_f$ via $\Theta$, the restrictions to $S'_{f'}$ of the divisors $D'_{t_i}$ and $D'_y$ are respectively fibres of the genus $2$ fibration, of class $\delta^*\Gamma$, and $R_\infty$. So the restriction map $\Cl(T')\rightarrow\Cl(S_f)$ is $(u,v)\mapsto u\,\delta^*\Gamma+v\,R_\infty$.
\item Every canonical surface of type (iii) with geometric genus $p_g$ on $\FF_r$ whose branch curve contains $\Gamma_\infty$ is isomorphic to $S'_{f'}$ for some $f'$ as above.
\end{enumerate}
\end{lemma}

\begin{proof}
(a) If $F'$ were reducible, then $\tilde f=h^2$ for some $h\in{\mathbb C}[t_0,t_1,x_0,y]$. Since $\tilde f$ is even in $y$, $h$ would be either even or odd in $y$, and then either $f'$ or $x_1f'$ would be a square in ${\mathbb C}[t_0,t_1,x_0,x_1]$. This is impossible, since $f=x_1f'$ is reduced.

On $\fs_5$ we have $x_0=y=0$, so $\tilde f=0$, and then $w=0$. But $V(x_0,y,w)\subset V(J')$, so $S'_{f'}\cap \fs_5=\emptyset$. On $S'_{f'}\cap\fs_2$ we have $y=w=0$, so $g_5(t_0,t_1)x_0^5=0$ with $x_0 \neq 0$: these are the finitely many points of $\fs_2$ over the roots of $g_5$.

(b) The map is equivariant with respect to the homomorphism $(\lambda,\mu)\mapsto(\lambda,\mu^2)$ of $({\mathbb C}^*)^2$, and it maps the complement of $V(J')\cup V(x_0,y)$ to the complement of $V(J)\cup V(x_0,x_1)$, so it induces a morphism $\Theta$ as stated. Since $(yw)^2=y^2\tilde f=f(t_0,t_1,x_0,y^2)$ on $S'_{f'}$, we have $\Theta(S'_{f'})\subset S_f$.

$\Theta$ restricts to an isomorphism $T' \setminus D'_y \rightarrow T \setminus D_{x_1}$, and it contracts $D'_y\setminus\fs_5$ to the curve $\{x_1=z=0\}$. Moreover it is easy to see that $\Theta$ is injective on $S'_{f'}\cap D'_y$ (essentially, this is because $\Gamma_\infty\subset B$). So $\Theta_{|S'_{f'}}\colon S'_{f'}\rightarrow S_f$ is injective. Since $S_f$ and $S'_{f'}$ are irreducible and $S_f$ is normal, by Zariski's main theorem $\Theta_{|S'_{f'}}$ is an isomorphism.

(c) Both $\Theta$ and $q$ commute with the projections to $\PP^1$, so $\Theta$ pulls back $\{t_i=0\}$ to $\{t_i=0\}$. Moreover the pull-back of $x_1$ is $y^2$, so $2D'_{y|S'_{f'}}=\delta^*\Gamma_\infty=2R_\infty$.

(d) By Lemma~\ref{lem: S_f}(b) such a surface is isomorphic to $S_f$ for an equation $f$ of its branch curve $\Gamma_\infty+B'$, so $f=x_1f'$. Then use (b).
\end{proof}

The class of $S'_{f'}$ is $(2a,10)=2\deg w$, so $S'_{f'}\sim 2D'_w$.

\begin{lemma}\label{lem: A}
The ring $\bigoplus_{k\geq0}\sR'_{k(2a,10)}$ is generated in degree $1$.
\end{lemma}

\begin{proof}
As in the proof of Lemma~\ref{lem: T0}(d), a monomial of degree $k(2a,10)$ is a product of $k$ monomials of degree $(2a,10)$ of the forms $w^2$, $t^{\beta}x_0^{c}y^{10-2c}$ with $0\leq c\leq 5$, and, if the exponent of $w$ is odd, exactly one $w\,t^{\beta}x_0^{c}y^{5-2c}$ with $0\leq c\leq 2$. This uses $2a-5r=d\geq0$ and $a-2r>0$.
\end{proof}

The divisor $D'_w$ is nef but not ample on $T'$: its degree on $\fs_5$ is zero, as $\fs_5$ does not meet $\{w=0\}$. The geometry of the corresponding contraction depends on $d$.

In the case $d>0$ the situation is analogous to the one of Lemma~\ref{lem: T0}. Let $\sigma'_0:=\langle u'_{t_0},u'_{t_1},u'_{x_0},u'_{y}\rangle$, and let $\Sigma'_0$ be the set of cones obtained from $\Sigma'$ by removing the three cones containing $\langle u'_{x_0},u'_{y}\rangle$, and adding $\sigma'_0$ and its faces. Let $T'_0:=X_{\Sigma'_0}$.

\begin{lemma}\label{lem: T'0}
Assume $d>0$. Then:
\begin{enumerate}[(a)]
\item $\Sigma'_0$ is a fan, and the identity of $N$ induces a toric morphism $\varphi'\colon T'\rightarrow T'_0$ contracting $\fs_5$ to a point $p'$ and restricting to an isomorphism $T'\setminus \fs_5\rightarrow T'_0\setminus\{p'\}$. In particular $\varphi'_*\colon\Cl(T')\rightarrow \Cl(T'_0)$ is an isomorphism.
\item $2D'_w$ is a very ample Cartier divisor on $T'_0$.
\item The sheaf $\sO_{T'_0}(K_{T'_0}+2D'_w)$ is generated by its global sections.
\end{enumerate}
\end{lemma}

\begin{proof}
(a) As in the proof of Lemma~\ref{lem: T0}(a), replacing \eqref{eq: wall} by
\[
u'_{t_0}+u'_{t_1}=(0,-r,-a)=\frac{d}{5}\,u'_{x_0}+\frac{a}{5}\,u'_{y},
\]
whose coefficients are positive since $d>0$, and using the linear form $(-1,5,-3)$, which is positive on the four rays of $\sigma'_0$.

(b) As in the proof of Lemma~\ref{lem: T0}(c), with $2D'_w$ in place of $D_z$, since $D'_w$ is not Cartier. Take $m_{\sigma'_0}=0$ and
\begin{align*}
m_{\langle t_1,x_0,w\rangle}&=(0,0,-2),& m_{\langle t_0,x_0,w\rangle}&=(-2a,0,-2),\\
m_{\langle t_1,y,w\rangle}&=(0,5,-2),& m_{\langle t_0,y,w\rangle}&=(-d,5,-2).
\end{align*}
On the rays not in $\sigma$ they take the values $0>-2$, $(2a,10)$, $(2a,10)$, $(d,5)$, $(d,5)$, all positive since $d>0$. So $2D'_w$ is Cartier and ample, and it is very ample by Lemma~\ref{lem: A}.

(c) As in the proof of Lemma~\ref{lem: gg}. Here $K_{T'_0}+2D'_w\in(b,2)$ with $b:=a-r-2$, and its global sections are spanned by the monomials $x_0t^\gamma$, $|\gamma|=b-r=\frac{p_g-r-2}{2}>0$, and $y^2t^\gamma$, $|\gamma|=b$. On the chart of each maximal cone containing $u'_w$, one of the sections $x_0t_{1-i}^{b-r}$, $y^2t_{1-i}^{b}$ is invertible. On the chart of $\sigma'_0$, a monomial $\mu=t^\alpha x_0^{i}y^{j}w^{-k}$ of degree $(b,2)$ has $2i+j=5k+2$ and $|\alpha|=b-ri+ka$. If $j\geq 2$, then $2i\leq 5k$, so $|\alpha|-b=ka-ri\geq \frac{k}{2}d\geq 0$ and $\mu$ is a multiple of some $y^2t^\gamma$. If $j\leq 1$, then $i\geq 1$ and $2(i-1)\leq 5k$, so $|\alpha|-(b-r)=ka-r(i-1)\geq 0$ and $\mu$ is a multiple of some $x_0t^\gamma$.
\end{proof}

By Lemma~\ref{lem: S'}(a) and Lemma~\ref{lem: T'0}(a), $\varphi'$ maps $S'_{f'}$ isomorphically onto a surface in $T'_0$ not containing $p'$, an ample Cartier divisor in $|2D'_w|$.

In the case $d=0$,  $2a=5r$, so $r=2s$, $a=5s$ and $p_g=4s-2$, with $s\geq 3$ since $p_g\geq r+4$. Here $|2D'_w|$ maps $T'$ onto a weighted projective space, contracting the whole divisor $D'_y$ onto a curve. Let
\[
\PP:=\PP(1,1,2s,5s)
\]
with coordinates $t_0,t_1,x_0,w$, let $\ell:=\{t_0=t_1=0\}\subset\PP$, and for $f'$ as in \eqref{eq: f'} let
\[
S^0_{f'}:=\{w^2=f'(t_0,t_1,x_0,1)\}\subset\PP,
\]
a surface of degree $10s$.

\begin{lemma}\label{lem: d=0}
Assume $d=0$. Then:
\begin{enumerate}[(a)]
\item The map $(t_0,t_1,x_0,w)\mapsto(t_0,t_1,x_0,1,w)$ induces an isomorphism $\PP\setminus\ell\rightarrow T'\setminus D'_y$.
\item Setting $y=1$ gives an isomorphism of graded rings
\[
\bigoplus_{k\geq 0}\sR'_{k(2a,10)}\rightarrow\bigoplus_{k\geq 0}{\mathbb C}[t_0,t_1,x_0,w]_{10sk}.
\]
In particular $\sO_\PP(10s)$ is invertible and very ample.
\item The sheaf $\sO_\PP(K_\PP)\otimes\sO_\PP(10s)=\sO_\PP(3s-2)$ is generated by its global sections.
\item For $f'$ as in Lemma~\ref{lem: S'}, $S^0_{f'}$ is normal, it meets $\ell$ in a single point $o$, and the isomorphism in (a) restricts to an isomorphism $S^0_{f'}\setminus\{o\}\rightarrow S'_{f'}\setminus R_\infty$.
\end{enumerate}
\end{lemma}

\begin{proof}
(a) Every orbit of $({\mathbb C}^*)^2$ in $\{y\neq0\}\subset{\mathbb C}^5\setminus V(J')$ meets $\{y=1\}$, in an orbit of the subgroup $\{\mu=1\}\cong{\mathbb C}^*$, which acts on the coordinates $t_0,t_1,x_0,w$ with weights $1,1,r,a$. Moreover a point with $y=1$ is in $V(J')$ if and only if $t_0=t_1=0$.

(b) A monomial $t^\alpha x_0^iy^jw^e$ has degree $k(2a,10)$ if and only if $|\alpha|+2si+5se=10sk$ and $j=10k-2i-5e$; the first equation says that $t^\alpha x_0^iw^e$ has degree $10sk$ in $\PP$, and then $j=|\alpha|/s\geq0$. So setting $y=1$ is a bijection between the monomial bases. The sheaf $\sO_\PP(10s)$ is invertible since $10s$ is a multiple of all the weights, and it is very ample by Lemma~\ref{lem: A}.

(c) We have $K_\PP=\sO_\PP(-7s-2)$. The global sections of $\sO_\PP(3s-2)$ are spanned by the monomials $t^\gamma$, $|\gamma|=3s-2$, and $x_0t^\gamma$, $|\gamma|=s-2$. On the chart $\{t_i\neq0\}$ the section $t_i^{3s-2}$ is invertible. On the charts $\{x_0\neq0\}$ and $\{w\neq0\}$ the sections are spanned by the monomials $\mu=t^\alpha x_0^{i}w^{e}$ of degree $3s-2$, with $e\geq0$ on the first chart and $i\geq0$ on the second. Since $|\alpha|=3s-2-2si-5se\equiv -2 \mod s$, we have $|\alpha|\geq s-2$. So $\mu$ is a multiple of some $x_0t^\gamma$, unless we are on $\{w\neq0\}$ and $i=0$; in that case $|\alpha|\equiv 3s-2 \mod 5s$, so $|\alpha|\geq 3s-2$ and $\mu$ is a multiple of some $t^\gamma$.

(d) Since $d=0$, $g_5$ is a nonzero constant and all the other $g_i$ have positive degree. So $S^0_{f'}\cap\ell=\{t_0=t_1=0,\ w^2=g_5x_0^5\}$, which is a single orbit of ${\mathbb C}^*$, that is a point $o$. The isomorphism in (a) maps $S^0_{f'}\setminus\{o\}$ onto $S'_{f'}\setminus D'_y=S'_{f'}\setminus R_\infty$ (Lemma~\ref{lem: S'}(c)), which is normal. So $S^0_{f'}$ is normal, being a Cartier divisor in $\PP$ that is normal outside $o$.
\end{proof}

Now we can compute the Cox ring of the very general surface of this type.

\begin{proposition}\label{prop: NL Gamma infty}
For $f'$ very general in $H^0(\FF_r,\sO_{\FF_r}(5\Gamma_\infty+2a\Gamma))$ the restriction map $\Cl(T')\rightarrow \Cl(S'_{f'})$ is an isomorphism. Equivalently, the canonical surface $S$ of type (iii) with branch curve $\Gamma_\infty+\{f'=0\}$ has
\[
\Cl(S)=\ZZ\,\delta^*\Gamma\oplus\ZZ\,R_\infty.
\]
In particular $\rho(S)=2$.
\end{proposition}

\begin{proof}
The equivalence of the two statements is Lemma~\ref{lem: S'}(c). Since $d\geq0$, the linear system $|5\Gamma_\infty+2a\Gamma|$ is base point free, and it cuts on $\Gamma_\infty$ the complete linear system of degree $d$. So for general $f'$ the curve $\Gamma_\infty+\{f'=0\}$ has only nodes.

We argue as in the proof of Proposition~\ref{prop: NL iii}. A monomial $t^\alpha x_0^iy^j$ of degree $(2a,10)$ has $j=10-2i$ even, so every element of $\sR'_{(2a,10)}$ in which $w^2$ has nonzero coefficient can be written uniquely as $\lambda\left((w+g)^2-\tilde f\right)$, with $\lambda \in {\mathbb C}^*$, $g\in{\mathbb C}[t_0,t_1,x_0,y]_{(a,5)}$ and $f'$ as in \eqref{eq: f'}. Moreover every such $g$ lies in $(t_0,t_1)\cdot(x_0,y)$, since $a-2r>0$, so the automorphism $w\mapsto w+g$ of $\sR'$ induces automorphisms of $T'$, of $T'_0$ and (setting $y=1$) of $\PP$, acting trivially on the class groups. So, as there, it is enough to check the assumptions of \cite{RS09}*{Theorem 1} for a suitable pair $(X,\sO_X(1))$, with the complete linear system.

If $d>0$ we take $X:=T'_0$ and $\sO_X(1):=\sO_{T'_0}(2D'_w)$: the assumptions hold by Lemma~\ref{lem: T'0}(b) and (c). So $\Cl(T'_0)\rightarrow\Cl(S'_{f'})$ is an isomorphism for $f'$ very general, and we conclude by Lemma~\ref{lem: T'0}(a).

If $d=0$ we take $X:=\PP$ and $\sO_X(1):=\sO_{\PP}(10s)$: the assumptions hold by Lemma~\ref{lem: d=0}(b) and (c). So $\Cl(\PP)\rightarrow\Cl(S^0_{f'})$ is an isomorphism for $f'$ very general, and then $\Cl(S^0_{f'})\cong\ZZ$ is generated by the class of $\{t_0=0\}$. By Lemma~\ref{lem: d=0}(d) we have $\Cl(S'_{f'}\setminus R_\infty)\cong\Cl(S^0_{f'}\setminus\{o\})\cong\Cl(S^0_{f'})$, so the exact sequence \cite{Ful98}*{Proposition 1.8}
\[
\ZZ\, R_\infty\rightarrow\Cl(S'_{f'})\rightarrow\Cl(S'_{f'}\setminus R_\infty)\rightarrow 0
\]
shows that $\Cl(S'_{f'})$ is generated by $R_\infty$ and $\delta^*\Gamma$. So $\Cl(T')\rightarrow\Cl(S'_{f'})$ is surjective, hence an isomorphism, since $\Cl(T')\cong\ZZ^2$ and $\rho(S'_{f'})\geq2$.
\end{proof}

\begin{theorem}\label{thm: Cox Gamma infty}
Let $S$ be a canonical surface of type (iii) with geometric genus $p_g$ on $\FF_r$ whose branch curve contains $\Gamma_\infty$, so $S\cong S'_{f'}$ for $f'$ as in \eqref{eq: f'}. The following are equivalent:
\begin{enumerate}[(a)]
\item $\Cl(S)$ is generated by $\delta^*\Gamma$ and $R_\infty$;
\item the natural map ${\mathbb C}[t_0,t_1,x_0,y,w]/(w^2-f'(t_0,t_1,x_0,y^2))\rightarrow\Cox(S)$ is an isomorphism of graded rings, with grading as follows
\[
\begin{array}{c|ccccc}
 & t_0,t_1 & x_0 & y & w & w^2-f'(t_0,t_1,x_0,y^2) \\ \hline
\deg & \delta^*\Gamma & r\delta^*\Gamma+2R_\infty & R_\infty & a\delta^*\Gamma+5R_\infty & 2a\delta^*\Gamma+10R_\infty
\end{array}
\]
with $a=\frac{p_g+2+3r}{2}$.
\end{enumerate}
These conditions hold for very general $f'$. In that case $S$ is a Mori dream space.
\end{theorem}

\begin{proof}
By Lemma~\ref{lem: S'}(c), (a) holds if and only if the restriction map $\Cl(T')\rightarrow\Cl(S)$ is surjective, and then it is an isomorphism, since $\Cl(T')\cong\ZZ^2$ and $\rho(S)\geq2$.

The proof is then the same as that of Theorem~\ref{thm: Cox iii}, applying \cite{AL12}*{Theorem 2.1} to $Z:=T'$ and $X:=S'_{f'}$, defined by the polynomial $F'$, which is irreducible by Lemma~\ref{lem: S'}(a). There are two differences.

First, $S'_{f'}$ is not contained in the smooth locus of $T'$. However, by Lemma~\ref{lem: T'}(b) and Lemma~\ref{lem: S'}(a), all the points of $S'_{f'}$ but finitely many are smooth points of $T'$. So the inclusion is still good, and condition (ii) of \cite{AL12}*{Theorem 2.1} holds since the complement of $\hat U_X$ in $\hat X$, which has dimension $4$, is a finite union of orbits of $({\mathbb C}^*)^2$.

Second, in condition (i) we have now $V(F')\cap V(x_0,y,w)=V(x_0,y,w)$ and $V(F')\cap V(t_0,t_1)=V(t_0,t_1,w^2-g_5(0,0)x_0^5)$ by \eqref{eq: f'}. Both have dimension $2$.

Finally, by Proposition~\ref{prop: NL Gamma infty}, (a) holds for very general $f'$.
\end{proof}

\begin{remark}
Also here the generators have a transparent geometric meaning. The zero locus of $y$ is $R_\infty$, and the zero locus of $w$ is the reduced preimage $R'$ of $B'$: the relation $w^2=f'(t_0,t_1,x_0,y^2)$ is the linear equivalence $2R'=\delta^*B'$. The ring ${\mathbb C}[t_0,t_1,x_0,x_1,z]/(z^2-f)$ of Theorem~\ref{thm: Cox iii} maps to $\Cox(S)$ by $x_1\mapsto y^2$, $z\mapsto yw$, and its image is the subring of the elements whose degree is in $\delta^*\Cl(\FF_r)$.
\end{remark}

\begin{remark}\label{rem: all strata}
For $p_g\leq 3r-4$ every surface in $\sM^{(iii)}_{p_g,r}$ has $\Gamma_\infty\subset B$. So Theorem~\ref{thm: Cox Gamma infty} gives the Cox ring of the very general surface in each stratum $\sM^{(iii)}_{p_g,r}$ with $2r-2\leq p_g\leq 3r-4$. This includes the open strata $\sM^{(iii)}_{2r-2,r}$, $r$ even.
\end{remark}

\section{The Cox ring of a very general Horikawa surface of type (i), (ii) or (iv)}\label{sec: type 12}

For all $m\ge 1$, we consider the standard weighted projective space $\PP(1,1,1,m)$, defined as $\Proj \sR$ for 
the polynomial ring $\sR:={\mathbb C}[x_0,x_1,x_2,y]$ with the grading
\begin{align*}
\deg x_0&=1,&
\deg x_1&=1,&
\deg x_2&=1,&
\deg y&=m.
\end{align*}

If a smooth surface of degree $2m$ in $\PP(1,1,1,m)$ has Picard number one, its Cox ring is easy to compute.
This cannot occur for $m=1,2$ since then the surface is a del Pezzo surface of degree $8$ (for $m=1$) or $2$ (for $m=2$), and they have Picard number respectively $2$ and $8$. So we assume $m \ge 3$.

\begin{prop}\label{prop: hypersurfaces} Assume $m \ge 3$. 
Let $S$ be a smooth hypersurface of degree $2m$ in $\PP(1,1,1,m)=\Proj {\mathbb C}[x_0,x_1,x_2,y]$, $\deg x_j=1$, $\deg y=m$. Let $f$ be a homogeneous polynomial of degree $2m$ defining $S$. 
Assume $\rho(S)=1$. 

Then, setting $H:={\mathcal O}_{\PP(1,1,1,m)}(1)|_S$,
\begin{align*}
\Pic(S) &=\ZZ\,H,&
\Cox(S)\cong {\mathbb C}[x_0,x_1,x_2,y]/(f).
\end{align*}
\end{prop}
\begin{proof}
For the sake of simplicity we set $\PP:=\PP(1,1,1,m)$.

Since the degree of $S$ is a multiple of $m$, $S$ is a Cartier divisor in $\PP$.
Being smooth and Cartier, $S$ lies in the smooth locus of $\PP$, that is, in the complement $\PP^\circ$ of its singular point $(0:0:0:1)$. The variety $\PP^\circ$ is smooth and simply connected, since it is the total space of the line bundle $\sO_{\PP^2}(m)$. By the Lefschetz hyperplane theorem \cite{GM88}*{Part II, Theorem 1.2}, applied to $\PP^\circ$ embedded by $|\sO_\PP(2m)|$, a general member of $|\sO_\PP(2m)|$ is simply connected. The smooth members of $|\sO_\PP(2m)|$ are the fibres of a proper submersion onto a connected base, so they are all diffeomorphic by Ehresmann's theorem: hence $S$ is simply connected.

Since $\rho(S)=1$ and $S$ is simply connected, $\Pic(S) \cong \Cl(S) \cong \ZZ$.
The self-intersection of $H$ is square free ($H^2=\frac{2m}{m}=2$) so  $H$ is a generator of $\Cl(S)$, and then 
\begin{equation}\label{eq: Pic(S)}
\Pic(S) =\ZZ\,H.
\end{equation}

It follows that  $\Cox(S)\cong {\mathbb C}[x_0,x_1,x_2,y]/(f)$ (and then $S$ is a Mori dream space) by  
applying the Artebani--Laface theorem \cite{AL12}*{Theorem 2.1}.

We check the assumptions of the Artebani--Laface theorem.
Since $S$ does not contain the unique singular point of $\PP$, the inclusion $S \rightarrow \PP$ is {\it good} in the sense of \cite{AL12}*{Definition 1.1}, and the condition (ii) in  \cite{AL12}*{Theorem 2.1} is verified. The condition (i) is obvious since the irrelevant ideal in the definition of a weighted projective space defines a point (so $\bar{S} \setminus \hat{S}$  has codimension at least two, in fact three, in $\bar{S}$). Finally the last condition (iii), asking that the map 
$\Cl(\PP) \rightarrow \Cl(S)$ is an isomorphism, is \eqref{eq: Pic(S)}.
\end{proof}

By a Noether--Lefschetz type argument the assumption on the Picard number is realized by a very general $S$.

\begin{prop}
Assume $m \ge 3$. Then the very general hypersurface $S$ of degree $2m$ in $\PP(1,1,1,m)=\Proj {\mathbb C}[x_0,x_1,x_2,y]$, $\deg x_j=1$, $\deg y=m$, has Picard number $\rho(S)=1$.
\end{prop}
\begin{proof}
Denote by $\sR_d$ the vector subspace of $\sR$ formed by the homogeneous polynomials of degree $d$. 
The multiplication map
\begin{equation}\label{eq: surjR}
\sR_{2m} \otimes \sR_{m-3} \rightarrow \sR_{3m-3}
\end{equation}
is obviously surjective (here is where we need the assumption $m \ge 3$).

Consider the weighted Jacobian ring 
\[
R(f):=\sR/J(f)
\]
where $J(f)$ is the ideal generated by the derivatives of $f$, and denote by $R(f)_d$ the image of $\sR_d$ under the natural projection. Then the surjectivity of \eqref{eq: surjR} implies the surjectivity of the multiplication map
\begin{equation}\label{eq: surjS}
R(f)_{2m} \otimes R(f)_{m-3} \rightarrow R(f)_{3m-3}.
\end{equation}
Then  $\PP$ is a complete simplicial toric threefold, 
$\mathcal O_\PP(2m)$ is ample and Cartier, $S$ is very general quasi-smooth and \eqref{eq: surjS} is surjective: by the Noether--Lefschetz theorem of Bruzzo and Grassi \cite{BG18}*{Theorem 4.2} it follows that $\rho(S)=\rho(\PP)=1$.
\end{proof}

Summing up we obtain
\begin{proposition}
For every $m\ge 3$ the very general hypersurface of degree $2m$ in $\PP(1,1,1,m)$ 
 has Picard number one.

Every smooth hypersurface of degree $2m$ in $\PP(1,1,1,m)$  of Picard number one is a Mori dream space with Cox ring
\[
\Cox(S)={\mathbb C}[x_0,x_1,x_2,y]/(f_{2m})
\]
where $\deg x_0=\deg x_1=\deg x_2=1$, $\deg y=m$, $f_{2m}$ of degree $2m$.
\end{proposition}
which, for  $m=4$ and $5$, gives
\begin{corollary}
The very general Horikawa surface of type (i) or (ii) has Picard number one.

Every smooth Horikawa surface of type (i) or (ii)  of Picard number one is a Mori dream space with Cox ring
\[
\Cox(S)={\mathbb C}[x_0,x_1,x_2,y]/(f_{2m})
\]
where $\deg x_0=\deg x_1=\deg x_2=1$, $\deg y=m$, $f_{2m}$ of degree $2m$, 
with $m$ equal respectively to $4$ or $5$.
\end{corollary}

Now we consider the surfaces of type (iv). Then $p_g\in\{4,5,6\}$, $k:=p_g-2$ and $\PP:=\PP(1,1,k,2k+2)=\Proj\sR$, $\sR:={\mathbb C}[x_0,x_1,y,w]$, with $\deg x_0=\deg x_1=1$, $\deg y=k$, $\deg w=2k+2$. By Corollary~\ref{cor: Horikawa canonical models} and its proof, every $S\in\sM^{(iv)}_{p_g}$ is a hypersurface $S=\{f=0\}\subset\PP$ with $f=w^2-g(x_0,x_1,y)$ homogeneous of degree $4k+4$. In particular $S$ meets the line $\{x_0=x_1=0\}$, which contains $\Sing\PP$, in finitely many points.

\begin{lemma}\label{lem: P iv}
Assume $k\in\{2,4\}$. Then
\begin{enumerate}[(a)]
\item $\sO_\PP(4k+4)$ is invertible and very ample;
\item $\omega_\PP\otimes\sO_\PP(4k+4)=\sO_\PP(k)$ is generated by its global sections.
\end{enumerate}
\end{lemma}

\begin{proof}
Set $d:=4k+4$.

(a) $\sO_\PP(d)$ is invertible since both $k$ and $2k+2$ divide $d$. We show that $\bigoplus_j\sR_{jd}$ is generated by $\sR_d$, which gives very ampleness. Let $\mu=x^\alpha y^bw^c$ have degree $jd$. Dividing by $w^2\in\sR_d$ we may assume $c\le1$. If $c=0$, since $k\mid d$, $\mu$ is divisible by $y^{b'}x^{\alpha'}\in\sR_d$ with $b'=\min(b,d/k)$. If $c=1$, $\mu$ is divisible by $wy^{b'}x^{\alpha'}\in\sR_d$, with $|\alpha'|=2k+2-kb'\le|\alpha|$, where $b'=\min(b,3)$ for $k=2$, and $b'=\min(b,2)$ for $k=4$ (here $|\alpha|\equiv 2\mod 4$, so $|\alpha|\ge 2$). Conclude by induction on $j$.

(b) $\omega_\PP=\sO_\PP(-3k-4)$ \cite{CLS11}*{Theorem 8.2.3}. The section $x_i^k$ (resp.\ $y$) generates $\sO_\PP(k)$ where $x_i\neq0$ (resp.\ $y\neq0$). On the chart $\{w\neq 0\}$, the sections of $\sO_\PP(k)$ are spanned by the monomials $x^\alpha y^bw^{-c}$ with $|\alpha|+kb=k+(2k+2)c$, $c\ge0$. Each of them is divisible by $y$ or by some $x^\gamma$ with $|\gamma|=k$, with quotient of degree $0$.
\end{proof}

\begin{theorem}\label{thm: Cox iv}
Let $S=\{f=0\}\in\sM^{(iv)}_{p_g}$. The natural map ${\mathbb C}[x_0,x_1,y,w]/(f)\rightarrow\Cox(S)$ is an isomorphism of graded rings if and only if the restriction $\ZZ\cong\Cl(\PP)\rightarrow\Cl(S)$ is an isomorphism.

This holds for very general $f$. In that case $S$ is a Mori dream space with
\[
\Cox(S)={\mathbb C}[x_0,x_1,y,w]/(w^2-g),
\]
\begin{align*}
 \deg x_0=\deg x_1=1,&& \deg y=p_g-2,&& \deg w=2p_g-2.
\end{align*}
\end{theorem}

\begin{proof}
We apply \cite{AL12}*{Theorem 2.1} to $Z:=\PP$ and $X:=S$. The surface $S$ is normal, and $f$ is irreducible. The non factorial points of $\PP$ lie on $\{x_0=x_1=0\}$, so they form a finite subset of $S$: the inclusion is good, and the complement of $\hat U_X$ in $\hat X$ is a finite union of ${\mathbb C}^*$-orbits, of codimension $2$. Finally $\bar X\setminus\hat X=\{0\}$. So conditions (i) and (ii) of \cite{AL12}*{Theorem 2.1} hold, and the first statement follows.

Let $p_g\in\{4,6\}$. Since $\PP$ is a normal projective toric threefold, it has rational singularities, so $K_\PP=\omega_\PP$ in the notation of \cite{RS09}. By Lemma~\ref{lem: P iv}, \cite{RS09}*{Theorem 1} applies to $X:=\PP$, $\sO_X(1):=\sO_\PP(4k+4)$ and the complete linear system. So $\Cl(\PP)\rightarrow\Cl(S)$ is an isomorphism for very general $f$, and in particular for very general $g$, since $f\mapsto f(x_0,x_1,y,w+h)$, $h\in\sR_{2k+2}$, induces automorphisms of $\PP$ acting trivially on $\Cl(\PP)$.

For $p_g=5$ the same holds by Proposition~\ref{prop: NL pg5}.
\end{proof}

For $p_g=5$ neither \cite{RS09}*{Theorem 1} nor \cite{BG18}*{Theorem 4.2} applies: every $S\in\sM^{(iv)}_5$ contains the point $P_y:=(0:0:1:0)$, where $\sO_\PP(16)$ is not Cartier. We use instead the Hodge theory of quasi-smooth weighted hypersurfaces.

\begin{proposition}\label{prop: NL pg5}
Let $p_g=5$, so $\PP=\PP(1,1,3,8)$. For very general $f\in\sR_{16}$ the restriction $\Cl(\PP)\rightarrow\Cl(S)$ is an isomorphism.
\end{proposition}

\begin{proof}
For general $f$, $S$ is quasi-smooth and its only singular point is $P_y$, of type $A_2$ (proof of Corollary~\ref{cor: Horikawa canonical models}). Let $R(f):=\sR/J(f)$ be the Jacobian ring.

\emph{$\rho(S)=1$.} By \cite{Dol82}*{Theorems 4.2.3 and 4.3.2}, since $1+1+3+8=13$, the primitive cohomology of $S$ is $H^{2,0}(S)\cong R(f)_3$, $H^{1,1}_0(S)\cong R(f)_{19}$, through an isomorphism of graded $\sR$-modules between $R(f)$ and the quotients of forms with poles along $S$. Hence, as in \cite{BG12}*{Proposition 3.4}, the differential of the period map is the multiplication $\sR_{16}\otimes R(f)_3\rightarrow R(f)_{19}$. This map is surjective: a monomial $x^\alpha y^bw^c$ of degree $19$ has $c\le 2$, so $|\alpha|+3b\ge 3$, and it is divisible by $y$ or by some $x^\gamma$ with $|\gamma|=3$. The proof of \cite{BG12}*{Lemmas 3.6 and 3.7} then applies verbatim, and gives $\rho(S)=1$ for very general $f$.

\emph{$\Cl(S)$ is torsion free.} The punctured affine cone $\hat S:=\{f=0\}\setminus\{0\}\subset{\mathbb C}^4$ is smooth, and it is simply connected since it retracts onto the link of the isolated singularity, which is $1$-connected by \cite{Mil68}*{Theorem 5.2}. The group ${\mathbb C}^*$ acts freely on the complement of the orbit over $P_y$, which has real codimension $4$ in $\hat S$, with quotient $S\setminus\{P_y\}$. So $S\setminus\{P_y\}$ is simply connected, and $\Cl(S)=\Pic(S\setminus\{P_y\})$ has no torsion, since a class of order $n>1$ would give a connected étale cyclic cover of degree $n$.

\emph{Conclusion.} So $\Cl(S)\cong\ZZ$. Let $D$ be a generator and $H=nD$, where $H$ is the image of the generator $\sO_\PP(1)$ of $\Cl(\PP)$. Since the only singularity of $S$ is an $A_2$ point, $D^2\in\frac13\ZZ$. As $H^2=\frac{16}{24}=\frac23=n^2D^2$, we get $n=\pm1$.
\end{proof}


\end{document}